\documentclass[11pt,reqno]{amsart}
\usepackage{amssymb,hyperref,tikz}
\usepackage{placeins}
\newtheorem{theorem}{Theorem}[section]
\newtheorem{corollary}[theorem]{Corollary}
\newtheorem{lemma}[theorem]{Lemma}
\newtheorem{proposition}[theorem]{Proposition}

\numberwithin{equation}{section}

\newcommand{\proofstep}[1]{\par\medskip\noindent\textbf{#1}\ }

\newcommand{\R}{\mathbb R}
\newcommand{\dd}{\mathrm d}
\newcommand{\spt}{\operatorname{spt}}
\newcommand{\tr}{\operatorname{tr}}
\newcommand{\osc}{\operatorname{osc}}
\newcommand{\dist}{\operatorname{dist}}
\newcommand{\eps}{\varepsilon}
\newcommand{\loc}{\mathrm{loc}}
\newcommand{\pt}{\partial}
\newcommand{\T}{\mathcal T}
\newcommand{\HH}{\mathcal H}
\DeclareMathOperator{\diver}{div}
\newcommand{\av}{\operatorname{avg}}
\newcommand{\E}{\mathcal E}
\newcommand{\G}{\mathcal G}

\title[Interior Regularity for Dir-stationary multi-valued maps]{Interior Regularity for Dir-stationary multi-valued maps}
\author[Sanghoon Lee]{Sanghoon Lee}
\address[Sanghoon Lee]{Research Institute of Mathematics,
Seoul National University, 1 Gwanak-ro, Gwanak-gu,
Seoul 08826, Republic of Korea}
\email{lsh514@snu.ac.kr}
\date{\today}

\begin{document}

\begin{abstract}
We prove local H\"older continuity for Dir-stationary $Q$-valued maps in dimensions $m\ge3$. 
\end{abstract}
\maketitle

\section{Introduction}\label{sec:introduction}

Multi-valued functions arise naturally as the linearized models of
minimal surfaces near planes of higher multiplicity, where Allard's
theorem \cite{All72} fails and branching can occur. To analyze this
phenomenon for area-minimizing integral currents, Almgren \cite{Alm00}
introduced Dirichlet-minimizing $Q$-valued functions, establishing their
interior H\"older continuity and an optimal bound on the dimension of
the singular set; a more accessible and improved account of this
regularity theory was later given by De~Lellis and Spadaro for both
$Q$-valued functions \cite{DLS} and area-minimizing currents
\cite{DLS14,DLS16a,DLS16b}. Beyond the area-minimizing setting,
multi-valued harmonic functions play an analogous role as blow-up models
in the stable codimension-one regularity theory of Wickramasekera
\cite{Wic14} (see also \cite{SW16}) and Minter--Wickramasekera
\cite{MW24}, where stability supplies strong \emph{a priori} control.

For general stationary integral varifolds, however, neither minimality
nor stability is available. Even in this generality, OpenAI
\cite{OpenAI-varifold} recently proposed a proof for the sharp bound
$\dim_{\mathcal H}\operatorname{Sing} V\le m-1$ for stationary integral
$m$-varifolds in Euclidean space of arbitrary codimension. The
corresponding linearized objects are \emph{Dir-stationary} $Q$-valued
maps, namely critical points of the Dirichlet energy under both outer
and inner variations. Their regularity remains a question of independent
analytic interest; in particular, it is natural to ask whether these two
first-variation identities alone guarantee that every such $W^{1,2}$ map
admits a locally H\"older continuous representative.

Dropping minimality changes the regularity theory drastically, even for
single-valued maps into Riemannian manifolds. While energy-minimizing
harmonic maps are smooth away from a singular set of codimension at
least three \cite{SU82}, weakly harmonic maps—although smooth in
dimension two \cite{Hel02}—can be everywhere discontinuous in
dimensions $m\ge 3$ \cite{Riv95}. Imposing stationarity under domain
variations restores partial regularity in dimensions $m\ge 3$ outside
a set of vanishing $(m-2)$-dimensional Hausdorff measure
\cite{Eva91,Bet93}, though codimension-two energy concentration and
defect measures can still arise \cite{Lin99,NV17}. For $Q$-valued maps
into $\R^n$, the target is flat, yet the non-smooth metric geometry of
$\mathcal A_Q(\R^n)$ introduces a strong nonlinearity where sheets
coincide, and without minimality no comparison maps are available.

In dimension $m=2$, C.-C.~Lin \cite{Lin14} proved interior continuity
for Dir-stationary $Q$-valued maps, and Hirsch and Spolaor \cite{HS}
subsequently gave an intrinsic proof (see also \cite{HSgraphs} for
$2$-valued stationary Lipschitz graphs in arbitrary dimension).
However, these continuity arguments rely on the holomorphicity of the
Hopf differential, a feature specific to dimension two. In higher
dimensions $m\ge 3$, the improved energy decay estimate in \cite{Lee}
yielded a Liouville theorem for bounded entire maps and the Lebesgue
property at every interior point. Yet continuity remained open, as
this estimate still allowed energy to concentrate at small scales and
bridge a macroscopic gap between sheets.

As noted in \cite[Sec.~1.2]{HS}, inner stationarity does not localize
to separated clusters: if a Dir-stationary map splits locally into
disjoint groups of sheets, each cluster satisfies its own outer
variation identity, whereas the individual inner variations need not
vanish and may cancel only in the sum. We therefore work from the
beginning with finite families of multi-valued maps sharing a single
global domain variation.

Let $m\ge 3$ and let $\Omega\subset\R^m$ be an open domain. We consider
a finite family of multi-valued maps
\[
  f=(f^b)_b, \qquad f^b\in W^{1,2}_{\loc}(\Omega,\mathcal A_{Q_b}(\R^n)), \qquad \sum_b Q_b=Q.
\]
We endow the product space with the metric $\G$ whose square is the sum
of the squared $\G$-distances (in the sense of \cite[Def.~0.2]{DLS}) on
the individual factors, and set $|f|^2:=\sum_{b,i}|f_i^b|^2$. Here and below, repeated domain indices
($j,k$) are summed. We say that $f$ is \emph{Dir-stationary} (or simply
\emph{stationary}) if it satisfies the following two first-variation
identities:
\begin{itemize}
  \item \textbf{Outer variation.} Each factor $f^b$ satisfies
  \begin{equation}\label{eq:outer}
    \int_\Omega \sum_i \partial_j f_i^b\cdot
    \big[\partial_{x_j}\Phi(x,f_i^b)+D_u\Phi(x,f_i^b)\partial_j f_i^b\big]\,\dd x=0
  \end{equation}
  for every smooth vector field $\Phi\in C^\infty(\Omega\times\R^n;\R^n)$
  compactly supported in $x$ with $|\Phi|+|D_x\Phi|\le C(1+|u|)$ and
  $|D_u\Phi|\le C$.

  \item \textbf{Inner (domain) variation.} The family $f$ satisfies the
  single global identity
  \begin{equation}\label{eq:inner}
    \int_\Omega \sum_{b,i}\big(|Df_i^b|^2\delta_{jk}-2\partial_j f_i^b\cdot\partial_k f_i^b\big)\partial_j X_k\,\dd x=0
  \end{equation}
  for every $X\in C_c^\infty(\Omega;\R^m)$.
\end{itemize}
We call a family $f=(f^b)_b$ \emph{average-free} if each factor $f^b$
has zero barycenter, that is, $\sum_{i=1}^{Q_b} f_i^b=0$ almost
everywhere.

Throughout, we follow the notation and Sobolev theory for $Q$-valued
functions in \cite{DLS}.

\begin{theorem}\label{main}
Let $m\ge 3$. There exist $\alpha\in(0,1)$ and $C>0$, depending only on
$m,n,Q$, such that every Dir-stationary family $f=(f^b)_b$ of
$Q_b$-valued maps on $B_1\subset\R^m$ with $\sum_b Q_b=Q$ admits a
representative with
\[
 [f]_{C^{0,\alpha}(B_{1/2})}\le C\|f\|_{L^2(B_1)}.
\]
\end{theorem}

Combining Theorem~\ref{main} with the dimension bound of \cite{HSgraphs}
for the set of maximal multiplicity then yields the sharp codimension-one
bound $\dim_{\HH}\Sigma(f)\le m-1$ for the singular set
in Corollary~\ref{cor:singular}.

\subsection{Motivation and main ideas}\label{subsec:motivation}

Our argument rests on three main ideas.

\begin{enumerate}
\item \textbf{Second-order obstructions from the stress-energy tensor.}
The inner variation equation \eqref{eq:inner} expresses the conservation
of the stress-energy tensor
\[
 \T_{jk}(f):=|Df|^2\delta_{jk}
 -2\sum_{b,i}\pt_j f_i^b\cdot\pt_k f_i^b,
 \qquad \diver\T(f)=0.
\]
Although its entries belong only to $L^1$, testing against suitable
vector fields allows us to detect the directions in which the energy
concentrates.

To illustrate this mechanism, consider the planar example of Hirsch and
Spolaor \cite[Remark~1.5]{HS}, extended constantly in the tangential
variables $y\in B_1^{m-2}$. On $B_1^{m-2}\times B_1^2$, let $f_a$ be
the two-valued map with sheets $\pm v_a$, where
\[
 v_a(z):=(1+a\log|z|)_+,\qquad r_a:=e^{-1/a}.
\]
Both sheets vanish on $\{|z|\le r_a\}$ and are harmonic outside this
disk, while at each fixed $z\ne 0$ their gap tends to $2$ as $a\to 0$.
Yet the energy of the two sheets on each normal disk is only
\[
 2\int_{B_1^2}|D_zv_a|^2\,\dd z=4\pi a,
\]
showing that the sheets can bridge a gap of order one at arbitrarily
small energy cost. Moreover, $f_a$ satisfies the outer variation equation
by the calculation in \cite[Remark~1.5]{HS}.

Under an inner variation, by contrast, the two sheets contribute
equally to the stress-energy tensor, since $\T(-v_a)=\T(v_a)$. To
isolate this effect, take a compactly supported vector field
$X=(0,\eta(y)\zeta(|z|)z)$---with $\eta$ nonnegative and nontrivial and
$\zeta=1$ near the origin---that dilates the normal disk near $z=0$.
For all sufficiently small $a$, integrating by parts on $\{|z|>r_a\}$
gives
\[
 \int \T(f_a):DX\,\dd x=4\pi a^2\int\eta(y)\,\dd y>0.
\]

The failure of inner stationarity thus appears only at order $a^2$, so
it vanishes in the limit after normalizing by the energy scale $a$. For
a general map, capturing this second-order effect is delicate: the
outer variation provides only weak control over the logarithmic profile,
whereas the stress-energy tensor is quadratic in the gradient and
therefore sensitive to remainder terms. The one-sided estimate for
Newtonian potentials in Proposition~\ref{heat} bounds how much the
remainder can subtract from the positive angular stress of this profile,
preventing cancellation and enabling us to detect the same obstruction
in the inner variation equation.

\item \textbf{Scale selection using the contact measure.}
In the center manifold construction of De~Lellis and Spadaro
\cite{DLS16a}, Whitney cubes determine the scales at which local sheet
averages are smoothed and glued. Near points where the two sheets of a
stationary graph meet, Hirsch and Spolaor \cite{HSgraphs} use the size
of a nearby Whitney cube to identify a radius at which the average
separation of the normal approximation is controlled, allowing them to
track the contact into the blow-up limit.

We likewise select radii around contact points, where a fixed gap $G$
between consecutive projected sheets vanishes. The outer variation yields
a contact measure $\mu$ carried by $\{G=0\}$, which we use to choose the
centers. At such a center $p$, the gap vanishes even though its average
on a surrounding ball is large; as the radius shrinks, this average must
therefore drop, and the inequality $\Delta G\le 2\mu$ bounds the drop in
terms of the $\mu$-mass across the intervening scales. Consequently, we
can retain radii at which the average gap remains large while the
$\mu$-mass on a small ball controls the energy and all contact measures
on a larger concentric ball.

While this comparison controls only total masses, we also need to know
how those masses are distributed within the larger ball. A dyadic
martingale estimate lets us select a retained pair $(p,r)$ at which each
rescaled contact measure is weakly close to a constant multiple of the
rescaled energy measure, with the constant for the selected measure
$\mu$ bounded away from zero.

\item \textbf{Normal energy moments and Allen--Cahn transition layers.}
For a nearly flat Allen--Cahn transition layer, its height above a
reference plane tracks how the layer varies along the plane: Wang
\cite{Wang} used stationarity to show that the normalized heights have
a harmonic limit, while for several interacting layers Wang and Wei
\cite{WW} derived equations governing their relative positions. A
similar question arises in our proof: at the selected scale, the energy
concentrates near a codimension-two plane, and we ask how its location
in the two normal directions varies as we move along this plane.

To capture this variation, write $x=(y,z)$ with $y$ along the plane and
$z\in\R^2$ normal to it, and view the energy in each normal slice as a
mass distribution. Its total mass is the zeroth moment $L(y)$, while
weighting the slice by the rescaled coordinate $z/\sqrt a$ gives the
first moment $m_1(y)$; wherever $L(y)>0$, the ratio $m_1(y)/L(y)$ is
precisely the center of mass of the slice in the rescaled normal
variables. Crucially, both moments are defined directly from the
energy, without assuming in advance that the energy concentrates along
a graph.

The inner variation governs how these moments vary with $y$. Tangential
variations show that $L$ is close to a positive constant $\kappa$,
whereas two further tests control $m_1$: one relates $D_y m_1$ to the
mixed products of tangential and normal derivatives, and the other
shows that these mixed products have small tangential divergence.
Taking the divergence of the first relation therefore implies that
$\Delta_y m_1$ is small, yielding a harmonic function $g$ such that
$m_1$ is close to $\kappa g$ in the sense of distributions.

The first moment alone, however, does not control how far the energy
spreads about its center---for instance, two equal masses on opposite
sides of the plane have zero first moment regardless of their distance
from the plane. To rule this out, we use the radial derivative estimate
at a second, smaller scale to show that the energy-weighted mean square
of $z/\sqrt a-g(y)$ is small in the inner cylinder. This is how the
displacement $g$ enters the final argument: in the mixed term of the
domain variation, we may replace the actual normal coordinate $z$ by
$\sqrt a\,g(y)$ with a controlled error.
\end{enumerate}

\subsection{Outline of the proof}\label{subsec:outline}

The proof splits into two parts. An inductive splitting scheme in
Section~\ref{induction} reduces Theorem~\ref{main} to a small-energy
separation criterion, Proposition~\ref{sep}. The remaining sections
prove Proposition~\ref{sep} by contradiction via a blow-up near a
codimension-two plane.

\medskip
\noindent\emph{1. Splitting and dyadic height decay (Section~\ref{induction}).}
We induct on the complexity of the family, defined as $Q$ minus the
number of factors; when the complexity is zero, every factor is a
single-valued harmonic map. By \eqref{eq:outer}, the barycenter of
each factor is harmonic, and subtracting these barycenters preserves
both \eqref{eq:outer} and \eqref{eq:inner}, so we may assume that $f$
is average-free.

Fix $x\in B_{1/2}$ and set $H(r):=\av_{B_r(x)}|f|^2$. Testing
\eqref{eq:outer} with $\Phi(x,u)=\phi(x)u$ yields $\Delta|f|^2=2|Df|^2$,
and integrating over balls gives
\[
 r^{2-m}\int_{B_{r/2}(x)}|Df|^2\le C_m\big(H(r)-H(r/2)\big).
\]
Fix a small threshold $\delta>0$. As long as $H(r/2)\le(1-\delta)H(r)$
along dyadic scales, $H(r)$ decays geometrically as a power of $r$,
yielding H\"older control at $x$ directly from subharmonicity. Once
this decay fails, we rescale $B_r(x)$ to $B_1$ and divide $f$ by
$\sqrt{H(r)}$. The rescaled family is uniformly bounded on $B_{1/2}$
with Dirichlet energy $O(\delta)$ and mean square at least $1-\delta$.
Projecting the sheets of each factor onto an orthonormal basis of
$\R^n$ and sorting each scalar list in nonincreasing order
$u_1\ge\cdots\ge u_q$, Poincar\'e's inequality shows that the ordered
projections are nearly constant in $L^2$. Since every list sums to
zero while the total mean square is close to $1$, some adjacent gap
has a definite positive average. For $\delta$ small enough,
Proposition~\ref{sep} upgrades this average gap to a uniform pointwise
lower bound on a smaller ball (for the Lebesgue representative of
\cite{Lee}), allowing us to split that factor across the gap into two
disjoint clusters of sheets and conclude by induction.

\medskip
\noindent\emph{2. Contact measures and two-scale selection (Sections~\ref{sec:projected-equations}--\ref{sampling}).}
To rule out gap collapse on sets too small for $L^2$ estimates to
detect, Section~\ref{sec:projected-equations} concatenates all ordered
scalar lists into a single map $w\in W^{1,2}_{\loc}(\Omega;\R^{nQ})$;
sorting preserves the energy density $e:=|Dw|^2=|Df|^2$ and the inner
variation \eqref{eq:inner}. Within each ordered list
$u_1\ge\cdots\ge u_q$, let $S_i:=\sum_{j=1}^i u_j$ and
$G_i:=u_i-u_{i+1}$. Testing \eqref{eq:outer} with smoothed indicators
of the top $i$ sheets shows that $\mu_i:=\Delta S_i$ is a non-negative
Radon measure carried by $\{G_i=0\}$ and that, with $\mu_0=\mu_q=0$,
\[
 \Delta G_i=2\mu_i-\mu_{i-1}-\mu_{i+1}.
\]
In particular, $\Delta G_i\le 2\mu_i$, so only $\mu_i$ can cause the
ball average of $G_i$ to decrease as the radius shrinks. Indexing all
gaps by $\beta$, we form the reference measure
$\lambda:=\E+\sum_\beta\mu_\beta=\Delta(|w|^2/2+\sum_\beta S_\beta)$,
where $\E:=e\,\dd x$. Because $|w|^2/2+\sum_\beta S_\beta$ is bounded,
dyadic sums $\sum_j r_j^{2-m}\lambda(B_{Kr_j}(p))$ are uniformly
bounded for every fixed $p$ and $K$.

Now suppose Proposition~\ref{sep} fails along a sequence with
$\eps:=\E(B_1)\to 0$. In Section~\ref{sampling}, comparing the drop in
the average of the selected gap $G$ with the dyadic bound on $\lambda$
produces a weighted family of pairs $(p,r)$ on which $\mu$, $\E$, and
$\lambda$ all have comparable scaled mass of order $a:=2^{-k}$, with
$k\to\infty$ as $\eps\to 0$. Averaging over these pairs and applying
$L^2$ orthogonality of martingale differences across shifted dyadic
grids, we select a single pair $(p,r)$ with two properties: the
energy-averaged radial derivative integral of $|(x-q)\cdot Dw(x)|^2$
is small at two scales, $r$ and $rs$ with $s:=k^{-6}$; and the
proportions of $\E$ and all $\mu_\beta$ within $\lambda$ oscillate
very little on average across subcubes down to side length $2^{-k}r$.

\medskip
\noindent\emph{3. Concentration near a codimension-two plane (Sections~\ref{sampling}--\ref{quant}).}
Rescaling $B_r(p)$ to $B_1$ via $T(\tilde x)=(\tilde x-p)/r$ and
dividing the pushforward measures by $ar^d$ (with $d:=m-2$) yields the
normalized energy measure $\Lambda:=a^{-1}|Dw|^2\,\dd x$ and
normalized contact measures $\sigma_\beta$, with $\sigma_*$ denoting
that of the selected gap. The subcube oscillation bound implies that
each $\sigma_\beta$ is close on $C^1$ tests to $c_\beta\Lambda$, with
$c_*\ge c>0$ since $\mu$ and $\E$ have comparable mass at the chosen
scale.

By monotonicity, $\Lambda$ satisfies the upper density bound
$\Lambda(B_\varrho(q))\le C\varrho^d$ and therefore cannot concentrate
near any affine $(d-1)$-plane. Consequently, the covariance matrix of
the normalized restriction of $\Lambda$ to $B_{2b_0}$ has at least $d$
eigenvalues bounded away from zero. Translating its barycenter to the
origin, aligning orthogonal coordinates $x=(y,z)\in\R^d\times\R^2$
with its eigenbasis, and using the unit-scale radial derivative bound
shows that both $D_y w$ and $z\cdot D_z w$ have $L^2$ norm $O(ka)$ on
$B_8$ (Proposition~\ref{prop:blowup}).

In Section~\ref{quant}, testing \eqref{eq:inner} with a cutoff normal
dilation upgrades this to the weighted energy bound
$\int_{C_2}(|D_y w|^2+|z|^2|Dw|^2)\,\dd x\le Ck^2a^2$. Subtracting the
mean $\bar w$ over an annulus away from $\{z=0\}$ and dividing by $a$
defines $W:=(w-\bar w)/a$, which satisfies
$\int_{C_{1/2}}(|W|^2+|D_y W|^2+|z|^2|DW|^2)\,\dd x\le Ck^2$. Fixing a
radial cutoff $\chi(|z|)$ equal to $1$ on $B_{1/4}^2$ and supported in
$B_{1/2}^2$, we integrate over the normal slices to define
\[
 \begin{aligned}
 L(y)&:=\int\chi\,\frac{e}{a}\,\dd z,
 & U_{\alpha\alpha'}(y)&:=\int\chi\,
              \frac{\pt_{z_\alpha}w\cdot\pt_{z_{\alpha'}}w}{a}\,\dd z,\\
 m_1(y)&:=\int\chi\,\frac{ze}{a^{3/2}}\,\dd z,
 & J_{i\alpha}(y)&:=\int\chi\,
              \frac{\pt_{y_i}w\cdot\pt_{z_\alpha}w}{a^{3/2}}\,\dd z.
 \end{aligned}
\]

\begin{figure}[ht]
\centering
\begin{tikzpicture}[scale=0.95]
  \fill[gray!18]
    plot[domain=-3.6:3.6, samples=60] (\x, {1.05 + 0.20*sin(50*\x) + 0.22}) --
    plot[domain=-3.6:3.6, samples=60] ({-\x}, {1.05 + 0.20*sin(-50*\x) - 0.22}) -- cycle;

  \draw[thick]
    plot[domain=-3.6:3.6, samples=60] (\x, {1.05 + 0.20*sin(50*\x)});

  \draw[dashed, thick] (-4.2,0) -- (4.3,0);
  \node[right, font=\small] at (4.35,0) {$\{z=0\}$};

  \draw[->] (-4.2,-0.35) -- (-4.2,2.25);
  \node[above, font=\small] at (-4.2,2.30) {$z\in\R^2$};

  \node[below, font=\small] at (0,-0.12) {$y\in\R^d$};

  \draw[<->] (2.8,0.04) -- (2.8,1.15);
  \node[right, font=\small] at (2.88,0.48) {$\sqrt{a}\,g(y)$};

  \draw[<->, thin] (-0.6,0.75) -- (-0.6,1.19);
  \node[right, font=\scriptsize] at (-0.55,0.97) {$O(ks)$};

  \node[font=\footnotesize, anchor=south, align=center] (cloud) at (-1.8,1.85)
    {$\Lambda,\sigma_\beta$ concentrated\\density $\approx\kappa$};
  \draw[->, thin] (cloud.south) -- (-1.8,1.10);

  \node[font=\footnotesize, anchor=south, align=center] (curve) at (2.1,1.95)
    {$z=\sqrt{a}\,g(y)$\\harmonic};
  \draw[->, thin] (curve.south) -- (2.1,1.29);
\end{tikzpicture}
\caption{Blow-up concentration near the codimension-two plane
$\{z=0\}$ determined by the barycenter and principal axes of $\Lambda$.
The rescaled energy $\Lambda$ and contact measures $\sigma_\beta$ have
nearly constant projected density $\kappa$; at scale $\sqrt a$, their
normal center of mass traces the harmonic graph $z=\sqrt a\,g(y)$ with
quadratic variance controlled at scale $s$.}
\label{fig:concentration}
\end{figure}
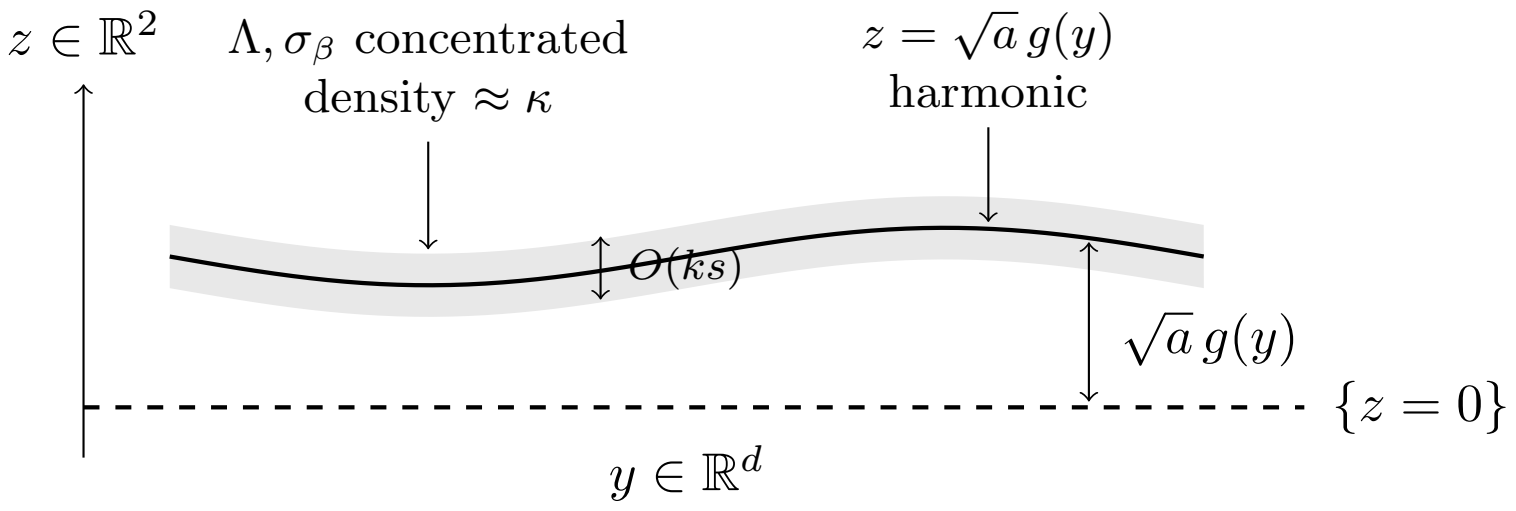

Testing \eqref{eq:inner} with four vector fields that are constant or
linear in $z$ yields approximate PDEs for these quantities. Solving
them in Proposition~\ref{prop:moments} produces a constant $\kappa>0$
and a harmonic map $g\colon B^d_{1/3}\to\R^2$ such that, in
distributional norms,
\[
 L\approx\kappa,\qquad 2U\approx\kappa I_2,\qquad
 m_1\approx\kappa g,\qquad 2J\approx-\kappa D_y g.
\]

Thus $\Lambda$ concentrates near $\{z=0\}$ with nearly constant
projected density $\kappa$—analogous to the codimension-two defect
measures of stationary harmonic maps \cite{Lin99}—while at scale
$\sqrt a$ its normal center of mass traces the harmonic graph
$z=\sqrt a\,g(y)$. Each rescaled contact measure is close to a constant multiple of
$\dd y\otimes\delta_0$ when tested against $C^2$ functions. Since the
components of $\Delta W$ are differences of rescaled contact measures,
this gives $\Delta W\approx 2\pi\gamma\,\dd y\otimes\delta_0$ for some
$\gamma\in\R^{nQ}$. To see why $\gamma\ne 0$, suppose the selected gap
occurs at position $i$ in its list; summing the first $i$ components
of $\Delta W$ in that list recovers $\sigma_*$, so the corresponding
coefficients satisfy $2\pi\sum_{j=1}^i\gamma_j=\kappa c_*>0$.

At the smaller scale $s=k^{-6}$, the radial derivative estimate controls
how far the energy spreads around $z=\sqrt a\,g(y)$. More precisely,
\[
 \int_{B_{1/4}^d\times B_{s/8}^2}
 \left|\frac{z}{\sqrt a}-g(y)\right|^2\,\dd\Lambda
 \le Ck^2s^2,
\]
as illustrated in Figure~\ref{fig:concentration}.

\medskip
\noindent\emph{4. Angular stress and the heat-equation estimate (Sections~\ref{signed}--\ref{qend}).}
We examine the stress-energy tensor $\T(W)$ in polar coordinates
$(\rho,\theta)$ on $z\in\R^2$. Since
$\Delta W\approx 2\pi\gamma\,\dd y\otimes\delta_0$ near $\{z=0\}$, we
decompose $W=\gamma\log\rho+h+q$, where $h$ is smooth and harmonic and
$q$ is a lower-order remainder. Because $\gamma\log\rho$ depends only
on $\rho$, its angular stress exhibits a positive inverse-square
singularity:
\[
 \T_{\theta\theta}(\gamma\log\rho)
 =|D_y(\gamma\log\rho)|^2+|\pt_\rho(\gamma\log\rho)|^2
  -|\pt_\theta(\gamma\log\rho)|^2
 =\frac{|\gamma|^2}{\rho^2}.
\]

Let $\chi$ be the radial cutoff used in the moment estimates, equal to
$1$ for $\rho\le 1/4$ and supported in $\{\rho<1/2\}$. Set
$\rho_0:=k^{-20}$ and choose a smooth non-increasing function $\zeta$
equal to $1$ for $\rho\le\rho_0$ and proportional to $\rho_0/\rho$
for $\rho\ge 2\rho_0$. For a fixed non-negative, nonzero cutoff
$\eta(y)$, we call the integral of $\T_{\theta\theta}(W)$ against
$\Psi:=\eta\chi(-\rho\zeta')$ the \emph{angular flux} of $W$.

For the logarithmic profile, polar coordinates give
\[
 \int\Psi\,\T_{\theta\theta}(\gamma\log\rho)\,\dd x
 =2\pi|\gamma|^2\int\eta\,\dd y+O(\rho_0).
\]
The radial integral is close to $1$ because $\zeta$ decreases from $1$
to $0$ and is already $O(\rho_0)$ where $\chi$ cuts off.

The contributions of the smooth harmonic term $h$ and its cross terms
are $o(1)$, leaving the angular stress of the remainder $q$ to be
controlled from below. This step is subtle: away from $\{z=0\}$,
$\|q\|_{L^2}$ decays faster than any negative power of $k$, yet
$\T_{\theta\theta}(q)$ is quadratic in $Dq$ and indefinite in sign.
In addition, the vector-valued source $\Delta q=\Delta W$ away from
$\{z=0\}$ has mixed signs, so positivity cannot be exploited directly.

In Section~\ref{signed}, we overcome this obstacle with a
heat-equation estimate for vector-valued sources
(Proposition~\ref{heat}). For a potential $P$ solving $-\Delta P=\nu$,
evolving $\nu$ and $|\nu|$ along the heat semigroup bounds the negative
part of any constant-direction stress integral directly in terms of the
total mass $|\nu|(\R^m)$, the $(m-2)$-growth bound of $|\nu|$, and the
energy norm $\|DP\|_2$.

Away from $\{z=0\}$, the total variation $|\Delta W|$ has
super-polynomially small mass. Localizing $q$ and freezing $e_\theta$
on small balls therefore yields
$\int\Psi\,\T_{\theta\theta}(q)\,\dd x\ge -o(1)$. Combining this with
the logarithmic contribution establishes the angular flux lower bound
\[
 \int\Psi\,\T_{\theta\theta}(W)\,\dd x
 \ge 2\pi|\gamma|^2\int\eta\,\dd y-o(1)
\]
of Proposition~\ref{prop:flux}.

\medskip
\noindent\emph{5. Cancellation in the domain variation (Section~\ref{qend}).}
Finally, we test the inner variation of $W$ with
$X:=(0,\eta\psi z)$, where $\psi:=\chi\zeta$. For each fixed $y$,
this vector field is radial in the $z$-plane. In the core  region 
$\rho<\rho_0$, we have $\psi=1$, so the normal block of $DX$ is
$\eta(y)I_2$ and the two normal stresses appear through their sum
\[
 \T_{\rho\rho}(W)+\T_{\theta\theta}(W)=2|D_y W|^2.
\]
Where $\rho\ge 2\rho_0$ and $\chi=1$, the choice of $\zeta$ makes
$\rho\psi(\rho)$ constant. Hence $X$ is constant along each ray there,
so only the angular stress contributes to the normal part of the
variation. At a general radius $\rho$, the radial and angular
stretching rates are $\eta(\psi+\rho\psi')$ and $\eta\psi$,
respectively. Thus the normal part of $\T(W):DX$ is
\begin{align*}
 &\eta(\psi+\rho\psi')\T_{\rho\rho}+\eta\psi\T_{\theta\theta}\\
 &\qquad=\eta(\psi+\rho\psi')
          (\T_{\rho\rho}+\T_{\theta\theta})
          -\eta\rho\psi'\T_{\theta\theta}\\
 &\qquad=2\eta(\psi+\rho\psi')|D_y W|^2
          -\eta\rho\psi'\T_{\theta\theta}.
\end{align*}
Since $\psi=\chi\zeta$, the coefficient of the angular stress is
$-\eta\rho\psi'=\Psi-\eta\rho\chi'\zeta$, and the term involving
$\chi'$ contributes $O(k^2\rho_0)$ after integration. Differentiating
$\eta$ in $y$ gives the mixed term, so stationarity provides
\begin{align*}
 0={}&2\int\eta(\psi+\rho\psi')|D_y W|^2\,\dd x
      +\int\Psi\,\T_{\theta\theta}(W)\,\dd x\\
    &-2\int\psi(D\eta\cdot D_y W)\cdot(z\cdot D_z W)\,\dd x
      +O(k^2\rho_0).
\end{align*}

In the mixed term, the variance bound at scale $s=k^{-6}$ allows us
to replace $z$ by $\sqrt a\,g(y)$ at a cost of $o(1)$. Since $g(y)$
can then be taken outside the integral in $z$, the remaining mixed
derivative products give the entries of $J$, up to a negligible error
from replacing $\psi$ by $\chi$. Using $2J\approx-\kappa D_y g$ then
yields
\begin{align*}
 -2\int\psi(D\eta\cdot D_y W)\cdot(z\cdot D_z W)\,\dd x
 &=\frac{\kappa}{2}\int D\eta\cdot D_y(|g|^2)\,\dd y+o(1)\\
 &=-\kappa\int\eta|D_y g|^2\,\dd y+o(1),
\end{align*}
where the last equality follows by integration by parts, since
$\Delta_y g=0$.

For the tangential gradient term, $\zeta$ is chosen so that
$\zeta+\rho\zeta'\ge 0$ everywhere and $\zeta+\rho\zeta'=1$ on the
inner core $\{\rho<\rho_0\}$. Discarding
the non-negative region outside the core leaves
$2\int_{\{\rho<\rho_0\}}\eta|D_y W|^2\,\dd x$. Completing the square
via
\[
 \sum_i\left|\pt_{y_i}W+\sqrt a\sum_{\alpha=1}^2
                \pt_{y_i}g_\alpha\,\pt_{z_\alpha}W\right|^2\ge 0
\]
and inserting the moment approximations $2J\approx-\kappa D_y g$ and
$2U\approx\kappa I_2$ yields the matching lower bound
\[
 2\int\eta(\psi+\rho\psi')|D_y W|^2\,\dd x
 \ge \kappa\int\eta|D_y g|^2\,\dd y-o(1).
\]
Substituting both estimates into the balance identity cancels the two
$\kappa\int\eta|D_y g|^2\,\dd y$ terms, and combining what remains
with Proposition~\ref{prop:flux} gives
\[
 0\ge 2\pi|\gamma|^2\int\eta\,\dd y-o(1).
\]
Since $\gamma\ne 0$ and $\eta\ge 0$ is nontrivial, taking $k$
sufficiently large yields a contradiction, completing the proof of
Proposition~\ref{sep}.

\subsection*{Notation}
Fix an orthonormal basis of $\R^n$. For each factor $f^b$ and each
basis vector $\ell$, arrange the numbers $f_j^b\cdot\ell$ in nonincreasing
order and write the resulting list as
$u_1^{b,\ell}\ge\cdots\ge u_{Q_b}^{b,\ell}$. Within a single list we omit
$b,\ell$ and write $q=Q_b$. Across all lists, we index the gaps by
$\beta=(b,\ell,i)$ with $1\le i<Q_b$. Throughout, positive constants
$c,C$ may change from line to line and depend only on $m,n,Q$ (and on
$M,\delta$ in the proof of Proposition~\ref{sep}), with subscripts
indicating additional dependencies; we write $X\asymp Y$ for $cY\le X\le CY$.
We collect the most frequently used notation below.

\begin{itemize}
\item[-] $m, d$: The ambient dimension $m\ge3$ and the plane dimension $d=m-2$.

\item[-] $B_r(p), B_r^d, B_r^2$: Open Euclidean balls in $\R^m$, $\R^d$, and $\R^2$, with $B_r=B_r(0)$.

\item[-] $\av_E u$, $A_p u(r)$: The integral average $|E|^{-1}\int_E u$ and the ball average $\av_{B_r(p)}u$.

\item[-] $S_i, G_i$: The partial sum $\sum_{j=1}^i u_j$ and the adjacent gap $u_i-u_{i+1}$ in a single list.

\item[-] $w$: The map in $W^{1,2}_{\loc}(\Omega;\R^{nQ})$ obtained by concatenating all ordered lists.

\item[-] $e, \E$: The energy density $e=|Df|^2=|Dw|^2$ and the energy measure $\E=e\,\dd x$.

\item[-] $\T(w), \T_{\mathbf{e}\mathbf{e}}$: The stress-energy tensor $\T(w)_{jk}=e\delta_{jk}-2\pt_j w\cdot\pt_k w$ and its directional component $\T(w)\mathbf{e}\cdot\mathbf{e}$ for a unit vector $\mathbf{e}\in\R^m$.

\item[-] $\Theta_p(r)$: The scaled energy $r^{-d}\E(B_r(p))$.

\item[-] $\mu_\beta, \mu$; $\lambda$: The contact measures $\Delta S_\beta$ for gap $\beta$ and $\Delta S$ for the selected gap $G$; the reference measure $\lambda=\E+\sum_\beta\mu_\beta$.

\item[-] $\Theta_\mu(p,r), g_p(r)$: The contact weight $r^{-d}\mu(B_{b_0r}(p))$ and the ball average $\av_{B_r(p)}G$.

\item[-] $a, s, \rho_0$: The energy scale $a=2^{-k}$, the variance scale ratio $s=k^{-6}$, and the inner cutoff scale $\rho_0=k^{-20}$.

\item[-] $\Lambda, \sigma_\beta, \sigma_*$: The rescaled measures corresponding to $\E$, $\mu_\beta$, and $\mu$.

\item[-] $x=(y,z), \rho, C_r(p)$: Tangential and normal coordinates in $\R^d\times\R^2$, the normal distance $\rho=|z|$, and the cylinder $C_r(p)=B_r^d(p_y)\times B_r^2(p_z)$.

\item[-] $W, \Pi_0$: The normalized map $(w-\bar w)/a$ and the measure $\dd y\otimes\delta_0$ on $\{z=0\}$.

\item[-] $\|T\|_{-j;\Omega'}$, $O(k^{-\infty})$: The distributional $C^{-j}$ norm on $\Omega'$; any quantity bounded in absolute value by $C_N k^{-N}$ for every $N>0$.
\end{itemize}

\section{The projected equations}\label{sec:projected-equations}

\subsection{Ordered scalar projections}

Consider the symmetric $m\times m$ matrix $B$ with entries
\[
 B_{jk}:=\sum_{b,i}\partial_j f_i^b\cdot\partial_k f_i^b
 \qquad(1\le j,k\le m).
\]
At almost every point, the $(m+1)\times(m+1)$ matrix
\[
 \begin{pmatrix}
 |f|^2 & \tfrac12(D|f|^2)^{\mathsf t}\\
 \tfrac12 D|f|^2 & B
 \end{pmatrix}
\]
is the Gram matrix of $f$ (viewed as a single vector in $\R^{nQ}$) together with its $m$ first partial derivatives. Consequently, it is positive semidefinite and independent of the labeling of the sheets. Testing \eqref{eq:outer} with the identity map multiplied by a cutoff and
rewriting \eqref{eq:inner} in terms of $B$ yield, respectively,
\begin{equation}\label{eq:gram-system}
 \tfrac12\Delta |f|^2=\tr B,\qquad
 \diver B=\tfrac12 D\tr B
\end{equation}
in the weak sense. In particular, $|f|^2$ is weakly subharmonic, so $f$ is locally bounded;
thus test vector fields in \eqref{eq:outer} need not have compact support
in the target.

Fix an orthonormal basis of $\R^n$. For each factor $f^b$ (with $q=Q_b$) and
each target coordinate, arrange the scalar projections in nonincreasing order
$u_1\ge\cdots\ge u_q$, and concatenate the resulting lists into a single map
$w\in W^{1,2}_{\loc}(\Omega;\R^{nQ})$. Because sorting a scalar $q$-tuple is
an isometry from $(\mathcal A_q(\R),\G)$ into $\R^q$, each ordered list lies
in $W^{1,2}_{\loc}$. Moreover, sorting preserves the matrix $B$: for almost
every $x$,
\[
 \partial_j w(x)\cdot\partial_k w(x)=B_{jk}(x)
 \qquad(1\le j,k\le m).
\]

To see this, fix a direction $\xi$ and take absolutely continuous selections
along almost every line parallel to $\xi$ \cite[Prop.~1.2]{DLS}. Sorting a
scalar list along such a line permutes its derivatives almost everywhere,
since any two entries have the same derivative almost everywhere on their
coincidence set. Summing the squares over all lists gives
$|\partial_\xi w|^2=\sum_{b,i}|\partial_\xi f_i^b|^2$, and applying this identity to $\xi=e_j$, $e_k$, and $e_j+e_k$ and expanding
$|\partial_j w+\partial_k w|^2$ yields the claim.

The map $w$ records the energy and the projected gaps, whereas we return
to the original map $f$ whenever the metric $\G$ is needed. Rewriting
\eqref{eq:outer} and \eqref{eq:inner} (equivalently,
\eqref{eq:gram-system}) in terms of $w$ yields
\begin{equation}\label{staterr}
 \begin{gathered}
 |w|^2=|f|^2,\qquad e:=|Dw|^2=|Df|^2,\qquad \Delta(|w|^2/2)=e,\\
 \int_\Omega \T(w):DX\,\dd x=0,\qquad \T(w)_{jk}:=e\delta_{jk}-2\pt_j w\cdot\pt_k w,
 \end{gathered}
\end{equation}
where the Laplacian identity holds in the weak sense.

For any compactly supported Lipschitz vector field $X$, its standard
mollifications $X_\varepsilon$ satisfy
$\|DX_\varepsilon\|_{L^\infty}\le\|DX\|_{L^\infty}$ and
$DX_\varepsilon\to DX$ almost everywhere by the Lebesgue
differentiation theorem. Since the stress-energy tensor belongs to
$L^1$, the domain variation identity extends to $X$ by dominated
convergence.

Testing with $X(x)=\eta(|x-p|)(x-p)$
for a radial cutoff $\eta$ gives the monotonicity formula
\begin{equation}\label{mono}
 \Theta_p(r):=r^{-d}\E(B_r(p)),\qquad
 \Theta_p'(r)=2r^{-d}\int_{\partial B_r(p)}|\partial_r w|^2\,\dd\HH^{m-1}.
\end{equation}
Here $\Theta_p$ is locally absolutely continuous in the radius, and
the identity for the derivative holds for almost every radius.

\subsection{Lebesgue representatives and contact measures}\label{sec:lebesgue}

By the Lebesgue property of Dir-stationary maps \cite[Thm.~1.5]{Lee},
we may choose a representative of $f$ such that
\begin{equation}\label{precise}
 \lim_{r\downarrow0}\av_{B_r(p)}\G(f(x),f(p))^2=0
 \qquad\text{for every }p\in\Omega .
\end{equation}
Indeed, on any interior ball where $|f|\le M$, appending well-separated
constant coordinates $t_b\in\R$ (with $|t_b-t_{b'}|>2\sqrt Q\,M$ for
$b\ne b'$) to the sheets of each factor $f^b$ embeds $f$ isometrically as
a single Dir-stationary $Q$-valued map into $\R^{n+1}$, so \eqref{precise}
follows directly from the single-factor case.

For a single ordered list $u_1\ge\cdots\ge u_q$, define the partial sums and
adjacent gaps by
\[
 S_0:=0,\qquad S_i:=\sum_{j=1}^i u_j\quad (1\le i\le q),\qquad
 G_i:=u_i-u_{i+1}\quad (1\le i<q).
\]
These functions inherit the Lebesgue
property \eqref{precise}. In particular, any bound $G_i\ge c$ holding
almost everywhere on an open ball holds at every point of that ball.

Moreover, if $\psi\in W^{1,2}$ is bounded and compactly supported, and
every point is a Lebesgue point of $\psi$, then $\psi$ is Borel measurable
and $\int\psi\,\dd\mu$ is well-defined for any Radon measure
$\mu\in W^{-1,2}_{\loc}$, with
\begin{equation}\label{test-pairing}
 \langle\mu,\psi\rangle=\int \psi\,\dd\mu .
\end{equation}
Indeed, let $\psi_\varepsilon\in C_c^\infty$ be standard mollifications of
$\psi$, supported in a fixed compact set $K$. Since $\psi_\varepsilon\to\psi$
in $W^{1,2}$, we have
$\langle\mu,\psi_\varepsilon\rangle\to\langle\mu,\psi\rangle$. On the
other hand, because every point is a Lebesgue point of $\psi$,
$\psi_\varepsilon\to\psi$ pointwise everywhere with
$|\psi_\varepsilon|\le\|\psi\|_{L^\infty}$; as $|\mu|(K)<\infty$,
dominated convergence yields
$\int\psi_\varepsilon\,\dd\mu\to\int\psi\,\dd\mu$. Passing to the limit
in $\langle\mu,\psi_\varepsilon\rangle=\int\psi_\varepsilon\,\dd\mu$ gives
\eqref{test-pairing}.

To track where a gap closes, we apply the outer variation to the sum
of the largest $i$ projections. Its Laplacian records contact between
the $i$th and $(i+1)$st entries.

\begin{lemma}\label{lem:projected}
In each ordered list, the distributions $\mu_i:=\Delta S_i$ are
non-negative Radon measures in $W^{-1,2}_{\loc}(\Omega)$ satisfying
\begin{equation}\label{charges}
 \mu_0=\mu_q=0,\quad G_i\mu_i=0,\qquad
 \Delta G_i=2\mu_i-\mu_{i-1}-\mu_{i+1}\quad (1\le i<q)
\end{equation}
in the sense of distributions.
\end{lemma}

\begin{proof}
Fix $1\le i<q$ and let $\ell$ be the projection direction. Choose a
smooth nondecreasing function $\theta\colon\R\to[0,1]$ such that
$\theta=0$ on $(-\infty,-1]$, $\theta=1$ on $[1,\infty)$, and
$\theta'>0$ on $(-1,1)$.

\proofstep{Step 1: Construction of non-negative approximations.}
For $\eps>0$ and $x\in\Omega$, let $t(x)$ be the midpoint of the closed
interval of solutions $s\in\R$ to
\[
 \sum_{j=1}^q \theta\Big(\frac{u_j(x)-s}{\eps}\Big)=i.
\]
This interval is nonempty by continuity and monotonicity; moreover, when
$G_i(x)>2\eps$ it is precisely $[u_{i+1}(x)+\eps,u_i(x)-\eps]$, so
$t(x)=(u_i(x)+u_{i+1}(x))/2$. Both endpoints are nondecreasing in each
$u_j$ and shift by $c$ when all $u_j$ are shifted by $c$. Hence $t$ is
$1$-Lipschitz in the maximum norm and belongs to $W^{1,2}_{\loc}(\Omega)$.

Set
\[
 \theta_j:=\theta\Big(\frac{u_j-t}{\eps}\Big),\qquad
 a_j:=\frac1\eps\theta'\Big(\frac{u_j-t}{\eps}\Big).
\]
Testing \eqref{eq:outer} with
$\Phi(x,v)=\phi(x)\theta((v\cdot\ell-t(x))/\eps)\ell$ (justified for
fixed $\eps>0$ by smooth approximation of $t$ in $W^{1,2}_{\loc}$ and
almost everywhere, since $\theta$ and $\theta'$ are bounded) yields
\[
 -\int_\Omega D\phi\cdot\sum_j\theta_j Du_j\,\dd x
 =\int_\Omega\phi\sum_j a_j Du_j\cdot(Du_j-Dt)\,\dd x
 \qquad(\phi\in C_c^\infty(\Omega)).
\]
Differentiating $\sum_j\theta_j\equiv i$ gives
$\sum_j a_j(Du_j-Dt)=0$ almost everywhere, so we may subtract $Dt$ from
the first factor on the right-hand side to obtain
\[
 -\int_\Omega D\phi\cdot\sum_j\theta_j Du_j\,\dd x
 =\int_\Omega\phi\sum_j a_j|Du_j-Dt|^2\,\dd x
 =:\int_\Omega\phi\,\dd\mu_i^\eps .
\]
In particular, $\mu_i^\eps$ is a non-negative Radon measure, and every
$a_j$ vanishes wherever $G_i>2\eps$.

\proofstep{Step 2: Convergence as $\eps\downarrow 0$.}
We claim that $\sum_j\theta_j Du_j\to DS_i$ almost everywhere as
$\eps\downarrow 0$. Where $G_i>0$, we eventually have $G_i>2\eps$, so
$\theta_j=\mathbf{1}_{\{j\le i\}}$ and $\sum_j\theta_j Du_j=DS_i$.
Where $G_i=0$ (a tie $u_i=u_{i+1}$), the entries strictly above and
strictly below the tied block eventually have weights $1$ and $0$,
respectively; the remaining weights sum to the number of positions
occupied by the block among the first $i$ entries, and all entries in
the block share the same gradient almost everywhere on the tie set.
By dominated convergence, $\sum_j\theta_j Du_j\to DS_i$ strongly in
$L^2_{\loc}(\Omega)$. Consequently, $\mu_i^\eps\to\Delta S_i=:\mu_i$
strongly in $W^{-1,2}$ on every ball compactly contained in $\Omega$,
and $\mu_i$ is a non-negative Radon measure.

\proofstep{Step 3: Proof of $G_i\mu_i=0$.}
Since every $a_j$ vanishes on $\{G_i>2\eps\}$, for any non-negative
$\phi\in C_c^\infty(\Omega)$ we have
\[
 0\le\int_\Omega\phi G_i\,\dd\mu_i^\eps
 \le 2\eps\int_\Omega\phi\,\dd\mu_i^\eps\longrightarrow 0
 \qquad\text{as }\eps\downarrow 0,
\]
because $\int_\Omega\phi\,\dd\mu_i^\eps$ stays bounded by distributional
convergence. Since $\phi G_i\in W^{1,2}_0(\Omega)$, the local $W^{-1,2}$
convergence and \eqref{test-pairing} yield
$\int_\Omega\phi G_i\,\dd\mu_i=0$, hence $G_i\mu_i=0$. Finally,
$\mu_q=0$ by harmonicity of the barycenter, and the formula for
$\Delta G_i$ follows from $G_i=2S_i-S_{i-1}-S_{i+1}$.
\end{proof}

We now restore the indices of the factor and the projection.
For $\beta=(b,\ell,i)$ as in Section~\ref{sec:introduction}, write
$G_\beta:=u_i^{b,\ell}-u_{i+1}^{b,\ell}$. Lemma~\ref{lem:projected} gives
\begin{equation}\label{eq:contact-beta}
 \mu_\beta:=\Delta S_\beta
 =\Delta\!\left(\sum_{j=1}^i u_j^{b,\ell}\right)\ge0,
 \qquad G_\beta\,\mu_\beta=0 .
\end{equation}
In particular, we have $u_i^{b,\ell}=u_{i+1}^{b,\ell}$
$\mu_\beta$-almost everywhere. This equality of scalar
projections does not imply coincidence of the corresponding sheets.
Within each list,
\[
 \Delta u_i=\mu_i-\mu_{i-1},\qquad
 \sum_{j=1}^i\Delta u_j=\mu_i .
\]
It is easy to see that we can recover each contact measure from $\Delta w$.

\section{Separation and selection of scales}\label{sampling}

\begin{proposition}[Separation]\label{sep}
Fix $M,\delta>0$. There exists $\eps_0=\eps_0(m,n,Q,M,\delta)>0$
such that if $f$ satisfies \eqref{eq:outer} and \eqref{eq:inner} on
$B_1$ and, for some index $\beta$ with $G:=G_\beta$,
\[
 |f|\le M,\qquad \av_{B_1}G\ge\delta,\qquad \E(B_1)\le\eps_0,
\]
then $G\ge\delta/4$ throughout $B_{1/4}$ for the representative
\eqref{precise}.
\end{proposition}

We prove Proposition~\ref{sep} by contradiction; this standing assumption
remains in force through Section~\ref{qend}, where the contradiction is
reached. Suppose that Proposition~\ref{sep} fails for some fixed
$\delta>0$, so that $\eps:=\E(B_1)\to 0$ along a sequence of maps
satisfying the hypotheses of Proposition~\ref{sep} for which separation
fails on $B_{1/4}$ (in particular, $G(p_0)<\delta/4$ for some
$p_0\in B_{1/4}$). Passing to a subsequence, we fix the multiplicities
and the position of the gap $G$, and denote its partial sum and contact
measure by $S$ and $\mu:=\Delta S$. To control the energy and all
contact measures simultaneously via \eqref{dyadic-mass}, we introduce the
reference measure
\[
  \lambda:=\E+\sum_\beta\mu_\beta
  =\Delta\!\left(\frac{|w|^2}{2}+\sum_\beta S_\beta\right),
\]
where the sum includes the selected gap and the second identity follows
from \eqref{staterr} and \eqref{eq:contact-beta}. Throughout
Sections~\ref{sampling}--\ref{qend}, we suppress the sequence index, and
all constants $c,C$ may depend on $m,n,Q,M,\delta$ (but not on $\eps$)
unless indicated otherwise.

The argument proceeds in three steps. First, telescoping the drop in the
average of $G$ across dyadic scales against \eqref{dyadic-mass} yields
an initial ball $B_0$ where $\mu(B_0)>0$ controls $\lambda(4B_0)$ while
$\av_{B_0}G\ge 3\delta/4$. Second, repeating this comparison at
$\mu$-almost every point of $B_0$ produces a weighted family of pairs
$(p,r)$ from which we select one with small radial derivatives and small
oscillation of the ratios $\E/\lambda$ and $\mu_\beta/\lambda$. Finally,
rescaling around $p$ at scale $r$ forces $\lambda$ to concentrate near a
codimension-two plane with a non-trivial logarithmic normal profile,
contradicting the domain variation identity.

\subsection{Estimates for averages on balls}

For $u\in W^{1,2}_{\loc}$, denote its average on balls by
\[
 A_p u(r):=\av_{B_r(p)}u.
\]
If $\Delta u=\nu$ is a signed Radon measure, then $r\mapsto A_p u(r)$ is
locally absolutely continuous for $r>0$. Rescaling to $B_1$,
differentiating in $r$, and testing $\Delta u=\nu$ with
$(r^2-|x-p|^2)_+$ yield
\begin{equation}\label{mean-id}
 r(A_p u)'(r)=\av_{B_r(p)}(x-p)\cdot Du
 =\frac{1}{2|B_r|}\int_{B_r(p)}(r^2-|x-p|^2)\,\dd\nu(x)
\end{equation}
for almost every admissible $r$. When $\nu\ge 0$, integrating
\eqref{mean-id} from $r/2$ to $r$ gives
\begin{equation}\label{mean-bounds}
 c_m r^{-d}\nu(B_{r/2}(p))\le A_p u(r)-A_p u(r/2)
 \le C_m r^{-d}\nu(B_r(p)),
\end{equation}
where the lower bound uses only radii in $[3r/4,r]$.

For the selected gap $G$, we abbreviate $g_p(r):=A_p G(r)$; note that
$g_p(0+)=G(p)$ by \eqref{precise}. We have the following elementary estimates.

\begin{lemma}\label{lem:ball-averages}
Let $p\in B_{1/2}$.
\begin{enumerate}
\item[(i)] For any $K>0$ and $t_j:=2^{-j}t_0$
with $Kt_0\le 1/16$,
\begin{equation}\label{dyadic-mass}
 \sum_{j\ge 0}t_j^{-d}\lambda(B_{Kt_j}(p))\le C_K .
\end{equation}
\item[(ii)] For every admissible $r>0$,
\begin{equation}\label{loss}
 g_p(r)-g_p(r/2)\le C_m r^{-d}\mu(B_r(p)).
\end{equation}
\item[(iii)] If $B_{r_1}(q)\subset B_{r_2}(p)$
with $r_1\ge c_1 r_2$ and either $r_2\le 1/4$ or $B_{r_2}(p)=B_1$, then
\begin{equation}\label{compare-means}
 |g_q(r_1)-g_p(r_2)|\le C_{c_1}\Theta_p(r_2)^{1/2}\le C_{c_1}\sqrt\eps .
\end{equation}
\end{enumerate}
\end{lemma}

\begin{proof}
For (i), apply the lower bound in \eqref{mean-bounds} at $r=2Kt_j$ to the
bounded function $u:=|w|^2/2+\sum_\beta S_\beta$, whose Laplacian is
$\lambda$. Summing over $j\ge 0$ telescopes the right-hand side and yields
\eqref{dyadic-mass}.

For (ii), since $\Delta G\le 2\mu$ and the kernel $(r^2-|x-p|^2)_+$ in
\eqref{mean-id} is non-negative, integrating from $r/2$ to $r$ gives
\eqref{loss}.

For (iii), Poincar\'e's inequality on $B_{r_2}(p)$ together with
$|DG|^2\le 2e$ implies
$|g_q(r_1)-g_p(r_2)|\le C_{c_1}\Theta_p(r_2)^{1/2}$, and the second
inequality in \eqref{compare-means} follows from \eqref{mono}.
\end{proof}

\subsection{The initial ball}
We first find a ball on which the mean gap is still large, yet the
contact measure of this gap controls the total mass on a larger ball.

\begin{lemma}\label{lem:scales}
If $\eps>0$ is sufficiently small (depending only on $m,q,\delta$), then
there exist $p_0\in B_{1/4}$ and a dyadic $R\le 1/64$ such that
$B_0:=B_R(p_0)$ satisfies
\begin{equation}\label{initial}
 \mu(B_0)>0,\qquad
 \lambda(B_{4R}(p_0))\le C\mu(B_0),\qquad g_{p_0}(R)\ge 3\delta/4.
\end{equation}
\end{lemma}

\begin{proof}
Choose $p_0\in B_{1/4}$ with $g_{p_0}(0+)=G(p_0)<\delta/4$.
Set $R_i=2^{-i}/64$
for $i\ge0$. Comparing with the mean on $B_1$ via \eqref{compare-means}
gives $g_{p_0}(R_0)\ge7\delta/8$ for small $\eps$. Thus
\[
 I:=\min\{i\ge0:g_{p_0}(R_i)<3\delta/4\}
\]
is finite and positive. Summing \eqref{loss} over $[R_{i+1},R_i]$
for $0\le i<I$ gives
\[
 \delta/8\le g_{p_0}(R_0)-g_{p_0}(R_I)
 \le C_m\sum_{i<I}R_i^{-d}\mu(B_{R_i}(p_0)).
\]
On the other hand, \eqref{dyadic-mass} with $K=4$ bounds
$\sum_{i<I}R_i^{-d}\lambda(B_{4R_i}(p_0))$ by $C$.
Comparing the two sums yields an index $i<I$ with
$\mu(B_{R_i}(p_0))>0$ and
$\lambda(B_{4R_i}(p_0))\le C\mu(B_{R_i}(p_0))$.
Taking $R=R_i$, the last inequality in \eqref{initial}
follows from the minimality of $I$.
\end{proof}

Because $\mu(B_0)$ may be arbitrarily small, all subsequent weight
estimates for the excluded pairs will be measured against $\mu(B_0)$.

\subsection{Selection of radii at each center}

We fix the ball $B_0=B_R(p_0)$ from Lemma~\ref{lem:scales}. Since
$\mu(B_0)>0$, we can repeat the stopping argument at $\mu$-almost every
center $p\in B_0$. Because $\mu(B_0)$ has no uniform lower bound, we
will use $\lambda(4B_0)\le C\mu(B_0)$ in the next subsection to bound
the total weight of all excluded pairs by a small multiple of $\mu(B_0)$.

Fix $b_0:=2^{-10}$ and a power of two $L>10^5(1+\sqrt m)$, and define
the dyadic radii
\[
 r_j:=2^{-j}\frac{R}{4L}\qquad (j=0,1,\ldots).
\]
By \eqref{charges}, $G(p)=0$ for $\mu$-almost every $p\in B_0$. For each
such $p$, comparing $g_p(b_0r_0)$ and $g_{p_0}(R)$ with $g_{p_0}(2R)$
via \eqref{compare-means} gives
\[
 g_p(b_0r_0)\ge g_{p_0}(R)-C_{b_0,L}\sqrt\eps\ge 2\delta/3
\]
for $\eps$ sufficiently small. Define the stopping index and the weight
\[
 I(p):=\min\{j\ge0 : g_p(b_0r_j)<\delta/2\},\qquad
 \Theta_\mu(p,r):=r^{-d}\mu(B_{b_0r}(p)).
\]
Since $g_p(b_0r_0)\ge 2\delta/3$ and $g_p(0+)=0$, the index $I(p)$ is
finite and positive. We then define the set of retained pairs
$\mathcal P$ by
\begin{equation}\label{eligible}
\begin{aligned}
 \mathcal P:=\big\{(p,r_j) :\ &p\in B_0,\ G(p)=0,\ 0\le j<I(p),\\
 &\Theta_\mu(p,r_j)>0,\ \lambda(B_{Lr_j}(p))\le C_0\mu(B_{b_0r_j}(p))\big\}.
\end{aligned}
\end{equation}
Note that $\mathcal P$ is a Borel set, since ball masses and averages
are Borel measurable in $p$, and that every $(p,r_j)\in\mathcal P$
satisfies $g_p(b_0r_j)\ge\delta/2$.

The following lemma ensures that, for $C_0$ sufficiently large,
the set $\mathcal P$ is nonempty. In fact, at each contact point
in $B_0$, the sum of the normalized contact measures over the
retained radii is bounded below by a positive constant.

\begin{lemma}\label{selected-radii}
For $C_0$ sufficiently large, independently of $\eps$, the following hold.
\begin{enumerate}
\item[(i)] For every $p\in B_0$ with $G(p)=0$,
\begin{equation}\label{selected-sum}
 c\le\sum_{j:\,(p,r_j)\in\mathcal P}
 \Theta_\mu(p,r_j)\le C.
\end{equation}
\item[(ii)] For every $(p,r)\in\mathcal P$,
\begin{equation}\label{band}
 \Theta_\mu(p,r)\asymp
 r^{-d}\E(B_{2b_0r}(p))\asymp\Theta_p(Lr).
\end{equation}
\end{enumerate}
\end{lemma}

\begin{proof}
(i) Fix $p\in B_0$ with $G(p)=0$. By the definition of $I(p)$,
summing \eqref{loss} over $0\le j<I(p)$ gives
\[
 \frac{\delta}{6}
 \le g_p(b_0r_0)-g_p(b_0r_{I(p)})
 \le C_m b_0^{-d}\sum_{j<I(p)}\Theta_\mu(p,r_j).
\]
In particular, the sum on the right hand side is bounded below by a
constant $c_*>0$ independent of $p$ and $\eps$.

We claim that the discarded radii contribute at most $c_*/2$
to this sum. Indeed, by the definition of $\mathcal P$,
every $j<I(p)$ with $(p,r_j)\notin\mathcal P$ satisfies
\[
 \Theta_\mu(p,r_j)
 \le C_0^{-1}r_j^{-d}\lambda(B_{Lr_j}(p)).
\]
Consequently, \eqref{dyadic-mass} gives
\[
 \sum_{\substack{j<I(p)\\(p,r_j)\notin\mathcal P}}
 \Theta_\mu(p,r_j)
 \le C_0^{-1}\sum_{j\ge0}r_j^{-d}\lambda(B_{Lr_j}(p))
 \le \frac{C_L}{C_0}.
\]
Choosing $C_0$ sufficiently large, we obtain
\[
 \sum_{j:\,(p,r_j)\in\mathcal P}\Theta_\mu(p,r_j)
 \ge c_*-\frac{C_L}{C_0}\ge\frac{c_*}{2}.
\]
In particular, there is at least one retained radius at each
such $p$. The upper bound in \eqref{selected-sum} follows
directly from \eqref{dyadic-mass} with $K=b_0$.

\medskip
\noindent
(ii) Fix $(p,r)\in\mathcal P$. By \eqref{eligible},
\[
 \E(B_{Lr}(p))\le\lambda(B_{Lr}(p))
 \le C_0\mu(B_{b_0r}(p)).
\]
It therefore suffices to prove
\[
 \mu(B_{b_0r}(p))\le C\E(B_{2b_0r}(p)).
\]

Set $B=B_{2b_0r}(p)$ and $\bar G=\av_B G$.
Since $g_p(b_0r)\ge\delta/2$, \eqref{compare-means} gives
\[
 \bar G\ge g_p(b_0r)-C\sqrt\eps\ge\delta/3.
\]
Choose $\xi\in C_c^\infty(B)$ with $0\le\xi\le1$,
$\xi=1$ on $B_{b_0r}(p)$, and $|D\xi|\le C/r$.
Since $G=0$ $\mu$-almost everywhere, testing $\Delta S=\mu$
with $\xi(\bar G-G)$  yields
\begin{align*}
 \frac{\delta}{3}\mu(B_{b_0r}(p))
 &\le \bar G\int_B\xi\,\dd\mu\\
 &=\int_B\xi(\bar G-G)\,\dd\mu\\
 &=-\int_B DS\cdot D\big(\xi(\bar G-G)\big)\\
 &\le C\|DS\|_{L^2(B)}
 \left(r^{-1}\|G-\bar G\|_{L^2(B)}
 +\|DG\|_{L^2(B)}\right)\\
 &\le C\|DS\|_{L^2(B)}\|DG\|_{L^2(B)}
 \le C\E(B),
\end{align*}
where we used Poincar\'e's inequality.
Combining the two estimates proves \eqref{band}.
\end{proof}

\subsection{Simultaneous selection at two scales}
We define a measure $\Pi$ on $\mathcal P$ by setting, for each
non-negative Borel function $\Phi$ on $\mathcal P$,
\begin{equation}\label{pairs-weight}
 \int_{\mathcal P}\Phi\,\dd\Pi
 :=\int_{B_0}\sum_{j:\,(p,r_j)\in\mathcal P}
       \Theta_\mu(p,r_j)\Phi(p,r_j)\,\dd\mu(p).
\end{equation}
In particular, \eqref{selected-sum} gives
$c\mu(B_0)\le\Pi(\mathcal P)\le C\mu(B_0)$. Since the normalized energy may vary considerably among the
retained pairs, we first group them according to its dyadic
size. This allows us to derive estimates at the corresponding
energy level and to sum the measures of the exceptional sets
over all energy levels. We partition $\mathcal P$
into dyadic energy levels by setting
\[
 \mathcal P_k:=\{(p,r)\in\mathcal P:
       2^{-k}\le\Theta_p(Lr)<2^{1-k}\}.
\]
Since $0<\Theta_p(Lr)\le C\eps$, the smallest $k$ for which
$\mathcal P_k\ne\emptyset$ tends to infinity as $\eps\to 0$. On
$\mathcal P_k$, we write
\[
 a:=2^{-k},\qquad s:=k^{-6}.
\]
By \eqref{eligible} and \eqref{band}, every $(p,r)\in\mathcal P_k$
satisfies
\begin{equation}\label{group-size}
 \Theta_\mu(p,r)\asymp a,\qquad
 \mu(B_{b_0r}(p))\asymp\E(B_{2b_0r}(p))\asymp
 \lambda(B_{Lr}(p))\asymp ar^d,
\end{equation}
with implied constants independent of $k$, $p$, $r$, and $\eps$.

We seek a pair $(p,r)\in\mathcal P$ with two properties. First, the radial
derivative should be small at scales $r$ and $rs$ when averaged over centers
with respect to the energy; the larger scale determines the plane, while the
smaller controls the variance in Section~\ref{quant}. To measure this, set
\[
 P(q,\varrho):=\varrho^{-m}\int_{B_\varrho(q)}|(x-q)\cdot Dw|^2\,\dd x.
\]
Second, we want the relative proportions $\E(\mathcal D)/\lambda(\mathcal D)$
and $\mu_\beta(\mathcal D)/\lambda(\mathcal D)$ to vary little on average
across subcubes. We use dyadic cubes to exploit the orthogonality of martingale
differences in $L^2(\lambda)$. This allows us to control the
oscillation of the relative proportions across scales without
any doubling assumption on $\lambda$. Restricting $\lambda$ and its summands to $B_{4R}(p_0)$, we
define the Radon--Nikodym derivative
\[
 h:=\frac{\dd(\E,(\mu_\beta)_\beta)}{\dd\lambda}.
\]
Its components are non-negative and sum to $1$ $\lambda$-almost everywhere,
so $|h|\le 1$.

Because $R$ and $L$ are powers of two, $1024r$ is a power of two for every
$(p,r)\in\mathcal P$. To avoid boundary effects, we use a fixed finite family
of $3^m$ shifted dyadic grids in $\R^m$, each nested across scales, so that
every $(p,r)\in\mathcal P$ admits a grid cube $\mathcal D=\mathcal D(p,r)$
satisfying
\begin{equation}\label{grid-cube}
 \text{side length of }\mathcal D=1024r,\qquad
 B_{100r}(p)\subset \mathcal D\subset B_{Lr}(p)\subset B_{4R}(p_0).
\end{equation}

We use the standard ``one-third trick'' from harmonic analysis. Concretely, at side length $2^{-i}$, consider the three one-dimensional
half-open grids with endpoints $2^{-i}(\mathbb Z+(-1)^i\varsigma)$ for
$\varsigma\in\{0,1/3,2/3\}$. Each grid is nested across scales because
$3\varsigma\in\mathbb Z$, as shown by
\[
 2^{-i}(k+(-1)^i\varsigma)
 =2^{-(i+1)}\big(2k+3(-1)^i\varsigma+(-1)^{i+1}\varsigma\big).
\]
At scale $1024r$, the endpoints of distinct grids are separated by at least
$\frac{1}{3}(1024r)>200r$. Hence any interval of length $200r$ meets the
endpoints of at most one grid, and therefore lies inside a single interval of
at least one of the other two grids. Taking Cartesian products gives $3^m$
nested grids in $\R^m$. Since $B_{100r}(p)$ is contained in a coordinate cube
of side length $200r$, at least one of these grids contains a cube $\mathcal D$
of side length $1024r$ with $B_{100r}(p)\subset\mathcal D$. Its diameter is
$1024\sqrt m\,r$, so our choice of $L$ ensures
$\mathcal D\subset B_{Lr}(p)\subset B_{4R}(p_0)$. We fix an ordering of the
$3^m$ grids and define $\mathcal D(p,r)$ to be the cube from the first
admissible grid.

For any grid cube $\mathcal D$ with $\lambda(\mathcal D)>0$, define the mean
$h_{\mathcal D}$ and the depth-$k$ descendant average $h_{\mathcal D,k}$ by
\[
 h_{\mathcal D}:=\frac{1}{\lambda(\mathcal D)}\int_{\mathcal D} h\,\dd\lambda,\qquad
 h_{\mathcal D,k}\big|_{\mathcal D'}:=h_{\mathcal D'}
\]
on each subcube $\mathcal D'\subset\mathcal D$ (in the same grid) of side
length $2^{-k}$ times that of $\mathcal D$, setting $h_{\mathcal D,k}:=0$ on
$\lambda$-null subcubes.

We now select a pair $(p,r)\in\mathcal P$ satisfying both smallness
conditions.

\begin{lemma}\label{lem:sampling}
For sufficiently small $\eps$, there exist $k$ and $(p,r)\in\mathcal P_k$
such that, with $\mathcal D=\mathcal D(p,r)$,
\begin{align}
 A_k(p,r)&:=\frac{1}{ar^d}\int_{B_{10r}(p)}
          \sum_{t\in\{1,s\}}P(q,100rt)\,\dd\E(q)\le k^2a^2,
          \label{pinchoice}\\
 V_k(\mathcal D)&:=\int_{\mathcal D}|h_{\mathcal D,k}-h_{\mathcal D}|^2\,\dd\lambda
              \le a^{1/2}\lambda(\mathcal D).
          \label{alignment}
\end{align}
\end{lemma}

\begin{proof}
We fix $k$ and estimate the $\Pi$-measure of the pairs in $\mathcal P_k$
failing either inequality.

\proofstep{Step 1: Radial derivatives.}
For each $q\in\R^m$ and $j\ge 0$, set
\[
 E_j(q):=\{p\in B_0:(p,r_j)\in\mathcal P_k,\ |p-q|<10r_j\}.
\]
Fix $q$ and restrict all sums in $j$ below to those indices with
$\mu(E_j(q))>0$. For each such $j$, choose $p'\in E_j(q)$. Then
$E_j(q)\subset B_{20r_j}(p')$ and
$B_{200r_j}(q)\subset B_{Lr_j}(p')$, so \eqref{group-size} gives
\[
 \mu(E_j(q))\le Car_j^d,\qquad \Theta_q(200r_j)\le Ca.
\]
Using $\Theta_\mu(p,r_j)\le Ca$ from \eqref{group-size}, we obtain
\[
 \int_{E_j(q)}\frac{\Theta_\mu(p,r_j)}{ar_j^d}\,\dd\mu(p)\le Ca.
\]
Since every contributing $q$ lies in $B_{2R}(p_0)$, Tonelli's theorem
yields
\begin{equation}\label{radial-fubini}
 \int_{\mathcal P_k} A_k\,\dd\Pi
 \le Ca\int_{B_{2R}(p_0)}
       \sum_{t\in\{1,s\}}\sum_j P(q,100r_jt)\,\dd\E(q).
\end{equation}
Whenever the inner sum is nonempty, let $r_{\max}$ be the largest
contributing radius. For each fixed $t\in\{1,s\}$, the radii $100r_jt$
decrease geometrically, so for every $x\ne q$ the sum of $(100r_jt)^{-m}$
over those $j$ with $100r_jt>|x-q|$ is at most $C|x-q|^{-m}$.
Consequently,
\begin{align*}
 \sum_j P(q,100r_jt)
 &\le C\int_{B_{100r_{\max}}(q)}
       \frac{|(x-q)\cdot Dw|^2}{|x-q|^m}\,\dd x\\
 &\le C\int_0^{100r_{\max}}\Theta_q'(\varrho)\,\dd\varrho
 \le C\Theta_q(100r_{\max})\le C\Theta_q(200r_{\max})\le Ca,
\end{align*}
where the second line follows from integration in polar coordinates and
\eqref{mono} (using that $\Theta_q\ge 0$ is locally absolutely
continuous). Substituting this bound into \eqref{radial-fubini} and
applying \eqref{initial} gives
\[
 \int_{\mathcal P_k} A_k\,\dd\Pi
 \le Ca^2\E(B_{2R}(p_0))\le Ca^2\mu(B_0).
\]
By Markov's inequality,
\begin{equation}\label{radial-exception}
 \Pi\{(p,r)\in\mathcal P_k:A_k(p,r)>k^2a^2\}
 \le Ck^{-2}\mu(B_0).
\end{equation}

\proofstep{Step 2: Relative proportions of the measures.}
For a fixed grid, let $\bar h_i$ denote the piecewise constant function equal
to the $\lambda$-average $h_{\mathcal D}$ on each grid cube $\mathcal D$ of
side length $2^{-i}$ (and $0$ on $\lambda$-null cubes). The martingale
differences $\bar h_{i+1}-\bar h_i$ are pairwise orthogonal in $L^2(\lambda)$,
since each has mean zero on every cube of side length $2^{-i}$. Summing over
all cubes $\mathcal D$ in that grid, and using $|h|\le 1$ together with
\eqref{initial}, we obtain
\begin{align*}
 \sum_{\mathcal D} V_k(\mathcal D)
 &=\sum_i\|\bar h_{i+k}-\bar h_i\|_{L^2(\lambda)}^2
 =\sum_i\sum_{j=i}^{i+k-1}\|\bar h_{j+1}-\bar h_j\|_{L^2(\lambda)}^2\\
 &\le k\|h\|_{L^2(\lambda)}^2
 \le k\lambda(B_{4R}(p_0))\le Ck\mu(B_0).
\end{align*}
Summing over all $3^m$ grids, the same bound holds for the entire family of
cubes after adjusting $C$.

For each grid cube $\mathcal D$, its side length $1024r_j$ determines $r_j$
uniquely. Every center $p$ with $(p,r_j)\in\mathcal P_k$ and
$\mathcal D(p,r_j)=\mathcal D$ lies in $\mathcal D$ and satisfies
$\Theta_\mu(p,r_j)\le Ca$, so the total $\Pi$-measure of such pairs is at most
$Ca\mu(\mathcal D)\le Ca\lambda(\mathcal D)$. For any cube $\mathcal D$
failing \eqref{alignment}, this contribution is at most
$Ca^{1/2}V_k(\mathcal D)$. Summing over all such cubes $\mathcal D$ and
recalling $a=2^{-k}$ gives
\begin{equation}\label{alignment-exception}
 \Pi\{(p,r)\in\mathcal P_k:V_k(\mathcal D(p,r))>a^{1/2}\lambda(\mathcal D(p,r))\}
 \le Ck\,2^{-k/2}\mu(B_0).
\end{equation}

Finally, let $k_\eps$ be the smallest index $k$ with
$\mathcal P_k\ne\emptyset$. Since $k_\eps\to\infty$ as $\eps\to 0$, summing
\eqref{radial-exception} and \eqref{alignment-exception} over $k\ge k_\eps$
shows that the $\Pi$-measure of the pairs in $\mathcal P$ failing at least one
of the two estimates is at most
\[
 C\mu(B_0)\sum_{k\ge k_\eps}\big(k^{-2}+k\,2^{-k/2}\big)=o(\mu(B_0))
\]
as $\eps\to 0$. Since $\Pi(\mathcal P)\ge c\mu(B_0)>0$, for all sufficiently
small $\eps>0$ there exists a pair $(p,r)\in\mathcal P$ satisfying both
estimates.
\end{proof}

\subsection{Rescaling and choice of coordinates}
Fix $(p,r)\in\mathcal P_k$ as in Lemma~\ref{lem:sampling}, and set
$T(x):=(x-p)/r$. By a slight abuse of notation, we continue to denote
the rescaled map $w\circ T^{-1}$ and its scalar entries by $w$ and
$u_i$, respectively, and we define the rescaled measures
\[
 \Lambda:=\frac{T_\#\E}{ar^d}=\frac{|Dw|^2}{a}\,\dd x,\qquad
 \sigma_\beta:=\frac{T_\#\mu_\beta}{ar^d},\qquad
 \sigma_*:=\frac{T_\#\mu}{ar^d},
\]
where $\sigma_*$ corresponds to the selected gap $G$. For each rescaled
list, we have $\Delta u_i=a(\sigma_i-\sigma_{i-1})$, with
$\sigma_0=\sigma_{Q_b}=0$. We retain this notation under subsequent
rigid motions of the domain.

After rescaling, each contact measure is nearly proportional to the
energy measure on smooth test functions. Comparing radial derivatives at
several centers also singles out $m-2$ directions in which $w$ varies
little.

\begin{proposition}\label{prop:blowup}
There exist a translation of length at most $2b_0$ and a rotation such
that, after applying them and writing $x=(y,z)\in\R^d\times\R^2$, the
following hold. First,
\begin{align}
 &\Lambda(B_{4b_0})\ge c,\qquad \sigma_*(B_{4b_0})\ge c,
 \qquad \Lambda(B_{90})+\sum_\beta\sigma_\beta(B_{90})\le C,
 \label{err}\\
 &\Lambda(B_\varrho(q))\le C\varrho^d\qquad(q\in B_{90},\ 0<\varrho\le 90),
 \label{sampleupper}\\
 &\int_{B_9}\int_{B_{100t}(q)}|(x-q)\cdot Dw|^2\,\dd x\,\dd\Lambda(q)
 \le Ck^2a^2t^m\qquad(t\in\{1,s\}).
 \label{avpin}
\end{align}
Second, there exist constants $0\le c_\beta\le C$ with $c_*\ge c$ such
that, for every $\beta$ and every $\phi\in C_c^1(B_{90})$,
\begin{equation}\label{weakalign}
 |\langle\sigma_\beta-c_\beta\Lambda,\phi\rangle|
 \le Ca^{1/4}\|\phi\|_{C^1}.
\end{equation}
Finally,
\begin{equation}\label{tilt}
 \int_{B_8}\big(|D_y w|^2+|z\cdot D_z w|^2\big)\,\dd x\le Ck^2a^2.
\end{equation}
\end{proposition}

\begin{proof}
\proofstep{Step 1: Estimates before the rigid motion.}
By \eqref{group-size},
\[
 \Lambda(B_{2b_0})\ge c,\qquad
 \sigma_*(B_{b_0})\ge c,\qquad
 \Lambda(B_L)+\sum_\beta\sigma_\beta(B_L)\le C.
\]
Monotonicity yields \eqref{sampleupper} with $90$ replaced by $100$,
since for every $q\in B_{100}$ and $0<\varrho\le 100$,
\[
 \varrho^{-d}\Lambda(B_\varrho(q))
 \le 100^{-d}\Lambda(B_{100}(q))\le C.
\]
Moreover, \eqref{avpin} with $B_{10}$ in place of $B_9$ follows directly
from \eqref{pinchoice} by rescaling.

\proofstep{Step 2: Comparison of the rescaled measures.}
By \eqref{grid-cube} and \eqref{group-size},
\[
 \E(\mathcal D)\asymp\mu(\mathcal D)
 \asymp\lambda(\mathcal D)\asymp ar^d.
\]
Hence $c_\beta:=\mu_\beta(\mathcal D)/\E(\mathcal D)$ satisfies
$0\le c_\beta\le C$ and $c_*\ge c$. For any $\phi\in C_c^1(B_{100})$,
set $\Phi:=\phi\circ T$, so that
$\operatorname{supp}\Phi\subset B_{100r}(p)\subset\mathcal D$ by
\eqref{grid-cube}. Since the $\mu_\beta$-component of $h_{\mathcal D}$
equals $c_\beta$ times its $\E$-component, we have
\[
 |\langle\sigma_\beta-c_\beta\Lambda,\phi\rangle|
 \le \frac{C}{ar^d}
 \left|\int_{\mathcal D}\Phi(h-h_{\mathcal D})\,\dd\lambda\right|.
\]
Decompose
\[
 h-h_{\mathcal D}
 =(h-h_{\mathcal D,k})+(h_{\mathcal D,k}-h_{\mathcal D}).
\]
The first term has mean zero on each depth-$k$ descendant $\mathcal D'$
of $\mathcal D$, on which
$\osc_{\mathcal D'}\Phi\le C2^{-k}\|D\phi\|_\infty$. Using this
cancellation for the first term and Cauchy--Schwarz for the second, we
obtain
\begin{align*}
 \left|\int_{\mathcal D}\Phi(h-h_{\mathcal D})\,\dd\lambda\right|
 &\le C2^{-k}\lambda(\mathcal D)\|D\phi\|_\infty\\
 &\quad+\lambda(\mathcal D)^{1/2}
 V_k(\mathcal D)^{1/2}\|\phi\|_\infty\\
 &\le Ca^{1/4}\lambda(\mathcal D)\|\phi\|_{C^1},
\end{align*}
where we used \eqref{alignment} and $a=2^{-k}$. Dividing by $ar^d$
gives \eqref{weakalign} on $B_{100}$.

\proofstep{Step 3: Choice of a plane.}
Let $\nu$ be the probability measure obtained by normalizing the
restriction of $\Lambda$ to $B_{2b_0}$, and let
\[
 \bar q:=\int q\,\dd\nu(q),\qquad
 A:=\int(q-\bar q)\otimes(q-\bar q)\,\dd\nu(q)
\]
be its barycenter and covariance matrix, respectively. Denote the
eigenvalues of $A$ by $\gamma_1\ge\cdots\ge\gamma_m\ge 0$ and choose a
corresponding orthonormal eigenbasis $e_1,\ldots,e_m$.

We claim that $\gamma_d\ge c$. Indeed, for any affine $(d-1)$-plane
$V$, the intersection of $B_{2b_0}$ with the $\tau$-neighborhood of $V$
can be covered by $C\tau^{1-d}$ balls of radius $C\tau$. Hence
\eqref{sampleupper} (on $B_{100}$) and $\Lambda(B_{2b_0})\ge c$ give
\[
 \nu\{q:\dist(q,V)<\tau\}\le C\tau\le\tfrac12
\]
for a sufficiently small fixed $\tau>0$. Taking
$V=\bar q+\operatorname{span}\{e_1,\ldots,e_{d-1}\}$ and recalling
that $m=d+2$, we obtain
\[
 3\gamma_d\ge\sum_{i=d}^m\gamma_i
 =\int\dist(q,V)^2\,\dd\nu(q)
 \ge\tfrac12\tau^2.
\]

We now translate $\bar q$ to the origin and rotate so that
$e_1,\ldots,e_m$ become the standard coordinate basis, writing
$x=(y,z)\in\R^d\times\R^2$. Keeping the same notation for the
transformed measures and maps, we have
\[
 \int |(x-q)\cdot Dw|^2\,\dd\nu(q)
 =|x\cdot Dw|^2+\sum_{i=1}^m\gamma_i|\pt_iw|^2
 \ge |x\cdot Dw|^2+c|D_yw|^2,
\]
since $\nu$ is now centered at the origin and its covariance matrix is
diagonal. As $B_8\subset B_{100}(q)$ for every $q\in\spt\nu$,
integrating over $x\in B_8$ and applying \eqref{avpin} at $t=1$
(together with $\Lambda(B_{2b_0})\ge c$) gives
\[
 \int_{B_8}\big(|x\cdot Dw|^2+|D_yw|^2\big)\,\dd x
 \le Ck^2a^2.
\]
The identity $z\cdot D_zw=x\cdot Dw-y\cdot D_yw$ then yields
\eqref{tilt}.

Finally, the translation has length $|\bar q|\le 2b_0<1$. The resulting
rigid motion sends $B_{2b_0}$ into $B_{4b_0}$, while its inverse sends
$B_9$ and $B_{90}$ into $B_{10}$ and $B_{100}$, respectively. Hence
\eqref{err}--\eqref{weakalign} hold in the new coordinates.
\end{proof}

\section{Concentration near the plane}\label{quant}

Throughout this section, we work in the coordinates of
Proposition~\ref{prop:blowup}. Recall that $w$ denotes the rescaled map
after the translation and rotation, and that $\Lambda$ and
$\sigma_\beta$ denote the corresponding rescaled measures. We write
$x=(y,z)\in\R^d\times\R^2$ and $\rho:=|z|$, and recall that
\[
 e=|Dw|^2,\qquad \dd\Lambda=a^{-1}e\,\dd x,\qquad
 a=2^{-k},\qquad s=k^{-6},
\]
where $k\to\infty$ as $\eps\to 0$.

The estimate at $t=1$ in \eqref{avpin} was used to choose the plane
$\{z=0\}$. We now analyze how the energy is distributed near this
plane: its projection onto $\{z=0\}$ will have nearly constant density
$\kappa$, and its average normal displacement, measured in units of
$\sqrt a$, will be described by a harmonic function $g(y)\in\R^2$.
The estimate at $t=s$ in \eqref{avpin} will control the variance about
this average, which is needed to replace $z$ by $\sqrt a\,g(y)$ in
the mixed term of the domain variation in Section~\ref{qend}.

\subsection{Normal displacement and normalization}
For $p=(p_y,p_z)\in\R^d\times\R^2$ and $r>0$, set
\[
 C_r(p):=B_r^d(p_y)\times B_r^2(p_z),\qquad C_r:=C_r(0).
\]
The normal radial derivative $z\cdot D_z w$ in \eqref{tilt} controls
only the radial component of $D_z w$. The following consequence of
stationarity controls the full energy weighted by the squared distance
to any parallel plane $\{z=p_z\}$.

\begin{lemma}\label{lem:shift-hardy}
For every $p=(p_y,p_z)\in\R^d\times\R^2$ and $r>0$ with
$B_{4r}(p)\subset B_8$,
\begin{equation}\label{shift}
 \int_{C_r(p)}|z-p_z|^2 e\,\dd x
 \le C\int_{B_{4r}(p)}
       \big(|(x-p)\cdot Dw|^2+r^2|D_yw|^2\big)\,\dd x.
\end{equation}
In particular,
\begin{equation}\label{qtilt}
 \int_{C_2}\big(|D_yw|^2+\rho^2 e\big)\,\dd x\le Ck^2a^2.
\end{equation}
\end{lemma}

\begin{proof}
Set $Z:=z-p_z$ and $\phi:=(4r^2-|Z|^2)_+$. Choose a cutoff
$\eta\in C_c^1(B_{2r}^d(p_y))$ with $0\le\eta\le 1$, $\eta=1$ on
$B_r^d(p_y)$, and $|D\eta|\le C/r$. Then the Lipschitz vector field
$X=(0,\eta^2\phi Z)$ is supported in $\overline{C_{2r}(p)}\subset B_{4r}(p)$.
On $\{|Z|<2r\}$, the normal block of $DX$ is
$\eta^2(\phi I_2-2Z\otimes Z)$. Since there are two normal directions,
the trace of the normal block of the stress tensor is
\[
 \sum_{\alpha=1}^2\T(w)_{z_\alpha z_\alpha}
 =2e-2|D_zw|^2=2|D_yw|^2.
\]
Substituting $X$ into \eqref{staterr} and moving the term containing
$|Z|^2e$ to the left-hand side gives, with all integrals taken over
$C_{2r}(p)$,
\begin{align*}
 2\int\eta^2|Z|^2e
 &=2\int\eta^2\phi|D_yw|^2+4\int\eta^2|Z\cdot D_zw|^2\\
 &\quad-4\int\eta\phi(D\eta\cdot D_yw)\cdot(Z\cdot D_zw).
\end{align*}
Since $\phi\le 4r^2$ and $\phi|D\eta|\le Cr$, Young's inequality bounds
the right-hand side by $C\int_{C_{2r}(p)}(r^2|D_yw|^2+|Z\cdot D_zw|^2)$.
Using
\[
 Z\cdot D_zw=(x-p)\cdot Dw-(y-p_y)\cdot D_yw
\]
and $|y-p_y|<2r$ on $C_{2r}(p)$, together with $\eta=1$ on $C_r(p)$ and
$C_{2r}(p)\subset B_{4r}(p)$, we obtain \eqref{shift}. Finally, taking
$p=0$ and $r=2$ and noting that $|x\cdot Dw|\le 8|D_yw|+|z\cdot D_zw|$
on $B_8$, we deduce \eqref{qtilt} from \eqref{tilt}.
\end{proof}

To fix the additive constant in $w$, we subtract its mean on an
annulus where the weight $\rho^2$ is bounded below. The weighted
energy estimate then controls the $L^2$ norm up to the plane $\{z=0\}$.

\begin{lemma}\label{normalization}
Let $\Omega_0:=B_1^d\times\{1/2<|z|<3/4\}$ and
$\bar w:=\av_{\Omega_0}w$. Then $|\bar w|\le M$, and
\begin{equation}\label{qhardy}
 W:=\frac{w-\bar w}{a},\qquad
 \int_{C_{1/2}}\big(|W|^2+|D_yW|^2+\rho^2|DW|^2\big)\,\dd x\le Ck^2.
\end{equation}
\end{lemma}

\begin{proof}
The bound $|\bar w|\le M$ follows from $|w|\le M$, and the derivative
bounds in \eqref{qhardy} follow from \eqref{qtilt} after dividing by
$a^2$ (since $C_{1/2}\subset C_2$). Set $u:=w-\bar w$. Because
$\rho\ge 1/2$ on $\Omega_0\subset C_2$, Poincar\'e's inequality and
\eqref{qtilt} give
\[
 \int_{\Omega_0}|u|^2\,\dd x
 \le C\int_{\Omega_0}|Dw|^2\,\dd x
 \le C\int_{C_2}\rho^2 e\,\dd x
 \le Ck^2a^2.
\]

To extend this estimate up to $\{z=0\}$, choose a cutoff
$\xi\in C_c^\infty(B_{3/4}^2)$ with $0\le\xi\le 1$ and $\xi=1$ on
$B_{1/2}^2$. Since $u\in W^{1,2}(C_2)$ and $|u|\le 2M$, we have
$z\xi^2|u|^2\in W_0^{1,2}(B_{3/4}^2)$ for almost every $y\in B_1^d$.
Integrating $\diver_z(z\xi^2|u|^2)$ first in $z\in B_{3/4}^2$ (which
vanishes) and then over $y\in B_1^d$, and using $\diver_z z=2$ together
with $D_z u=D_z w$, we obtain, with all integrals over
$B_1^d\times B_{3/4}^2$,
\[
 \int\xi^2|u|^2
 =-\int\xi(z\cdot D_z\xi)|u|^2
   -\int\xi^2 u\cdot(z\cdot D_zw).
\]
Since $\operatorname{supp}(D_z\xi)\subset\{1/2\le|z|\le 3/4\}$, the
first term on the right-hand side is bounded by $C\int_{\Omega_0}|u|^2$.
By Young's inequality and $|D_zw|^2\le e$, the second term has absolute
value at most $\tfrac12\int\xi^2|u|^2+\tfrac12\int\xi^2\rho^2 e$.
Absorbing $\tfrac12\int\xi^2|u|^2$ into the left-hand side, noting that
$\xi=1$ on $C_{1/2}\subset B_1^d\times B_{1/2}^2$, and applying
\eqref{qtilt} gives \eqref{qhardy}.
\end{proof}

\subsection{Four identities from the domain variation}

Our goal is to show that the energy projected onto the plane
$\{z=0\}$ has nearly constant density and that its first normal
moment is approximately harmonic. We derive both properties from
the domain variation equation.

Fix a radial cutoff $\chi\in C_c^\infty(B_{1/2}^2)$ with
$0\le\chi\le 1$ and $\chi=1$ on $B_{1/4}^2$. Throughout this
subsection, Roman indices $i,j\in\{1,\ldots,d\}$ refer to
tangential coordinates ($\pt_i:=\pt_{y_i}$) and Greek indices
$\alpha,\alpha'\in\{1,2\}$ to normal coordinates
($\pt_\alpha:=\pt_{z_\alpha}$).

On $B_{1/2}^d$, let $L(y)$ denote the projected density of
$\chi\Lambda$ and $m_1(y)$ its first normal moment in units of
$\sqrt a$. We also introduce the matrix-valued functions $U$ and
$J$, arising from the normal and mixed components of the
stress-energy tensor, respectively. Explicitly, we set
\begin{equation}\label{moment-def}
 \begin{aligned}
 L(y)&:=\int\chi\,\frac{e}{a}\,\dd z,
 & U_{\alpha\alpha'}(y)&:=\int\chi\,
 \frac{\pt_\alpha w\cdot\pt_{\alpha'}w}{a}\,\dd z,\\
 (m_1)_\alpha(y)&:=\int\chi\,
 \frac{z_\alpha e}{a^{3/2}}\,\dd z,
 & J_{i\alpha}(y)&:=\int\chi\,
 \frac{\pt_iw\cdot\pt_\alpha w}{a^{3/2}}\,\dd z,
 \end{aligned}
\end{equation}
where all integrals are taken over $z\in\R^2$.

For a distribution $T$ on an open set $\Omega'$, we write
\[
 \|T\|_{-j;\Omega'}:=
 \sup\big\{|\langle T,\phi\rangle|:
 \phi\in C_c^\infty(\Omega'),\ \|\phi\|_{C^j}\le 1\big\},
\]
with the convention that this norm is understood componentwise
for vector- and matrix-valued distributions.

Testing the domain variation equation with tangential and normal
vector fields that are constant or linear in $z$ up to the cutoff
$\chi$, we obtain the following four identities up to small errors.

\begin{lemma}\label{moment-eq}
All norms in this lemma are taken on $B_{1/2}^d$, with $\|\cdot\|_1$
denoting the $L^1$ norm and $\|\cdot\|_{-1}:=\|\cdot\|_{-1;B_{1/2}^d}$.
We have
\begin{equation}\label{moment-size}
 \|L\|_1+\|U\|_1\le C,\qquad
 \|m_1\|_1+\|J\|_1\le Ck.
\end{equation}
Moreover, with $(\diver_y J)_\alpha:=\sum_i\pt_i J_{i\alpha}$,
\begin{align}
 \|D_y L\|_{-1}+\|2U-LI_2\|_{-1}
       &\le Ck^2a, \label{mom-zero}\\
 \|D_y m_1+2J\|_{-1}+\|\diver_y J\|_{-1}
       &\le Ck^2\sqrt a. \label{mom-first}
\end{align}
\end{lemma}

\begin{proof}
Since $C_{1/2}\subset B_{90}$, \eqref{err} gives
$\int_{C_{1/2}}e\,\dd x\le Ca$. Because
$|\pt_\alpha w\cdot\pt_{\alpha'} w|\le e$, this yields the first bound
in \eqref{moment-size}. For the second, Cauchy--Schwarz and
\eqref{qtilt} give
\[
 \int_{C_{1/2}}(\rho e+|D_yw||D_zw|)\,\dd x
 \le\big(\|\rho\sqrt e\|_{L^2(C_{1/2})}+\|D_yw\|_{L^2(C_{1/2})}\big)
    \|\sqrt e\|_{L^2(C_{1/2})}
 \le Cka^{3/2},
\]
and dividing by $a^{3/2}$ proves the second bound in \eqref{moment-size}.

In all four tests below we use the error bound
\begin{equation}\label{moment-errors}
 \int_{C_{1/2}}\big(|D_yw|^2+\rho|D_yw||D_zw|+|D\chi|e\big)\,\dd x
 \le Ck^2a^2,
\end{equation}
which follows from \eqref{qtilt} because
$\rho|D_yw||D_zw|\le\tfrac12(|D_yw|^2+\rho^2 e)$ and
$\spt D\chi\subset\{\rho\ge 1/4\}$ (so $|D\chi|\le C\rho^2$).
In the computations below, let $\phi\in C_c^\infty(B_{1/2}^d;\R^d)$ and
$\eta\in C_c^\infty(B_{1/2}^d)$, and let $e_1,e_2$ denote the standard
basis of $\R^2$. Repeated tangential indices $i,j$ are summed, while
displayed normal indices $\alpha,\alpha'$ are fixed.

\proofstep{Localized tangential translations.}
Take $X=(\chi\phi,0)$ in \eqref{staterr}. Since the tangential block
of $\T(w)$ is $e\delta_{ij}-2\pt_i w\cdot\pt_j w$, we obtain
\[
 a\int L\,\diver_y\phi\,\dd y
 =2\int\chi(\pt_i w\cdot\pt_j w)\pt_i\phi_j\,\dd x
   +O(k^2a^2)\|\phi\|_\infty,
\]
where the error collects the terms involving $D\chi$. By
\eqref{moment-errors}, the entire right-hand side is bounded by
$Ck^2a^2\|\phi\|_{C^1}$.

\proofstep{Normal linear fields.}
Take $X=(0,\chi\eta z_\alpha e_{\alpha'})$ in \eqref{staterr}.
Differentiating $z_\alpha$ picks out the normal stress entry
$e\delta_{\alpha\alpha'}-2\pt_\alpha w\cdot\pt_{\alpha'} w$, giving
\[
 a\int\eta(L\delta_{\alpha\alpha'}-2U_{\alpha\alpha'})\,\dd y
 =2\int\chi z_\alpha(\pt_i w\cdot\pt_{\alpha'} w)\pt_i\eta\,\dd x
   +O(k^2a^2)\|\eta\|_\infty.
\]
Applying \eqref{moment-errors} and dividing the identities from the
first two tests by $a$ yields \eqref{mom-zero}.

\proofstep{Tangential fields linear in the normal variables.}
Take $X=(\chi z_\alpha\phi,0)$ in \eqref{staterr}. The derivative
falling on $z_\alpha$ now produces the mixed stress entry
$-2\pt_i w\cdot\pt_\alpha w$, so
\begin{align*}
 a^{3/2}\left(\int (m_1)_\alpha\diver_y\phi\,\dd y
                  -2\int J_{i\alpha}\phi_i\,\dd y\right)
 &=2\int\chi z_\alpha(\pt_i w\cdot\pt_j w)\pt_i\phi_j\,\dd x\\
 &\quad+O(k^2a^2)\|\phi\|_\infty.
\end{align*}
The expression in parentheses equals
$-\langle D_y(m_1)_\alpha+2J_{\cdot\alpha},\phi\rangle$, and by
\eqref{moment-errors} the right-hand side is bounded by
$Ck^2a^2\|\phi\|_{C^1}$ (since $|z_\alpha|\le 1/2$ on $\spt\chi$).

\proofstep{Localized normal translations.}
Finally, taking $X=(0,\chi\eta e_\alpha)$ in \eqref{staterr} gives
\[
 2a^{3/2}\int J_{i\alpha}\pt_i\eta\,\dd y
 =\int\eta\sum_{\alpha'=1}^2
   (e\delta_{\alpha'\alpha}-2\pt_{\alpha'} w\cdot\pt_\alpha w)
   \pt_{\alpha'}\chi\,\dd x.
\]
The left-hand side equals $-2a^{3/2}\langle(\diver_y J)_\alpha,\eta\rangle$,
while the right-hand side is $O(k^2a^2)\|\eta\|_\infty$ by
\eqref{moment-errors}. Dividing the identities from the last two tests
by $a^{3/2}$ yields \eqref{mom-first}.
\end{proof}

\subsection{The projected density and the first moment}

Taking the divergence of $D_y m_1+2J$ and combining it with the bound
on $\diver_y J$ in \eqref{mom-first}, we see that $m_1$ is
approximately harmonic. We now approximate $m_1$ by a harmonic function
whose first derivatives will appear at the final domain variation. At the
same time, the near constancy of $L$ from \eqref{mom-zero}, together
with \eqref{weakalign}, allows us to identify the source of the
logarithmic term in $W$ as a constant vector multiple of the
$d$-dimensional Hausdorff measure on $\{z=0\}$. The lower bound on the
selected contact measure ensures that this vector is nonzero.

\begin{proposition}\label{prop:moments}
Let $Y:=B_{1/3}^d$. There exist a constant $\kappa$ with
$c\le\kappa\le C$ and a harmonic map $g:Y\to\R^2$ satisfying
$\|g\|_{C^j(Y)}\le C_j k$ for each integer $j\ge 0$ such that
\begin{equation}\label{qmoms}
 \begin{aligned}
 \|L-\kappa\|_{-2;Y}+\|2U-\kappa I_2\|_{-2;Y}&\le Ck^2a,\\
 \|m_1-\kappa g\|_{-2;Y}+\|2J+\kappa D_y g\|_{-3;Y}&\le Ck^2\sqrt a.
 \end{aligned}
\end{equation}
Let $\Pi_0:=\dd y\otimes\delta_0$ denote integration over $\{z=0\}$.
On $Y\times B_{1/2}^2$, suppressing the domain in the norms, we have
\begin{equation}\label{qsig}
 \|\Lambda-\kappa\Pi_0\|_{-2}\le Ck^2\sqrt a,\qquad
 \|\sigma_\beta-c_\beta\kappa\Pi_0\|_{-2}
       \le C(a^{1/4}+k^2\sqrt a).
\end{equation}
In particular, there exists a vector $\gamma\in\R^{nQ}$ such that
\begin{equation}\label{logprofile}
 \|\Delta W-2\pi\gamma\,\Pi_0\|_{-2}
 \le C(a^{1/4}+k^2\sqrt a),\qquad c\le|\gamma|\le C.
\end{equation}
\end{proposition}

\begin{proof}
\proofstep{Step 1: Harmonic approximation.}
Fix a radial mollifier $\psi\in C_c^\infty(B_{1/24}^d)$
of unit integral, positive on $\overline{B_{4b_0}^d}$, and set $\kappa:=(L*\psi)(0)$. Since
$\chi=1$ on $B_{4b_0}^2$, \eqref{err} and the definition of $L$ give
$c\le\kappa\le C$. Moreover, \eqref{mom-zero} yields
\[
 \|L-L*\psi\|_{-1;Y}
 +\|D_y(L*\psi)\|_{L^\infty(Y)}
 \le Ck^2a,
\]
where the first bound follows by expressing $L-L*\psi$ as an average
of line integrals of $D_yL$. Since $\kappa=(L*\psi)(0)$, this implies
$\|L-\kappa\|_{-1;Y}\le Ck^2a$.

On the other hand, \eqref{mom-first} gives
\[
 \|\Delta_y m_1\|_{-2;B_{1/2}^d}
 =\|\diver_y(D_y m_1+2J)-2\diver_y J\|_{-2;B_{1/2}^d}
 \le Ck^2\sqrt a.
\]
Choose $\xi\in C_c^\infty(B_{1/2}^d)$ equal to $1$ on $B_{5/12}^d$,
and let $N_d$ be the standard radial fundamental solution of
$\Delta_y$ (satisfying $\Delta_y N_d=\delta_0$). Set
\[
 E:=N_d*(\xi\Delta_y m_1),\qquad
 g:=\kappa^{-1}(m_1-E).
\]
Then $g$ is harmonic on $B_{5/12}^d$ and satisfies
\[
 \|E\|_{-2;B_{5/12}^d}\le Ck^2\sqrt a,
\]
because $\langle E,\phi\rangle=\langle\Delta_y m_1,\xi(N_d*\phi)\rangle$
and $\|\xi(N_d*\phi)\|_{C^2}\le C\|\phi\|_{C^2}$ for all
$\phi\in C_c^\infty(B_{5/12}^d)$ by the local integrability of $N_d$.
Since $\overline{B_{1/24}^d(y)}\subset B_{5/12}^d$ for every $y\in Y$,
the mean-value property gives $g=g*\psi$ on $Y$; combining
\eqref{moment-size} with the bound on $E$ therefore yields
$\|g\|_{C^j(Y)}\le C_jk$ for every integer $j\ge 0$. Substituting
$L=\kappa+(L-\kappa)$ and $m_1=\kappa g+E$ into
\eqref{mom-zero}--\eqref{mom-first} proves \eqref{qmoms}.

\proofstep{Step 2: Projection onto the plane.}
For $\Phi\in C_c^\infty(Y\times B_{1/2}^2)$, since $\chi=1$ on
$B_{1/4}^2$, we have
\[
 |\Phi(y,z)-\chi(z)\Phi(y,0)|\le C\rho\|\Phi\|_{C^1}.
\]
Because $\int_{C_{1/2}}\rho\,\dd\Lambda\le Ck\sqrt a$ by
\eqref{err}, \eqref{qtilt}, and Cauchy--Schwarz, it follows that
\[
 \left|\int\Phi\,\dd\Lambda-\int_Y\Phi(y,0)L(y)\,\dd y\right|
 \le Ck\sqrt a\,\|\Phi\|_{C^1}.
\]
Combining this with \eqref{qmoms} and \eqref{weakalign} yields
\eqref{qsig}.

Within each list, set $c_0=c_{Q_b}=0$ and define
$2\pi\gamma_i:=\kappa(c_i-c_{i-1})$. Since
$\Delta W_i=\sigma_i-\sigma_{i-1}$, subtracting consecutive estimates
in \eqref{qsig} yields the distributional bound in \eqref{logprofile},
with $|\gamma|\le C$ by $0\le c_\beta\le C$ and $\kappa\le C$. If the
selected gap $G$ occurs at position $i$, then
\[
 2\pi\sum_{j=1}^i\gamma_j=\kappa c_*\ge c,
\]
which gives $|\gamma|\ge c$ since $i\le Q$.
\end{proof}

Since $\Delta_z\log|z|=2\pi\delta_0$ on $\R^2$, the model source
$2\pi\gamma\,\Pi_0$ in \eqref{logprofile} is the Laplacian of
$\gamma\log\rho$. We will estimate the stress-energy tensor of the
difference $W-\gamma\log\rho$ in Section~\ref{qend}.

\subsection{Variance at the second scale}

The distributional estimate for $m_1$ in \eqref{qmoms} identifies
$\sqrt a\,g(y)$ as the average normal displacement. To substitute this
average into a product of two derivatives, we need a quadratic bound on
the fluctuation around it. This is where the smaller scale $t=s$ in
\eqref{avpin} enters.

\begin{lemma}\label{lem:var}
With $s=k^{-6}$, we have
\begin{equation}\label{qvar}
 \int_{B_{1/4}^d\times B_{s/8}^2}
       |z/\sqrt a-g(y)|^2\,\dd\Lambda\le Ck^2s^2.
\end{equation}
\end{lemma}

\begin{proof}
Choose a non-negative radial function $\varphi\in C_c^\infty(B_{1/4}^d)$
with $\int_{\R^d}\varphi=1$. For $y\in B_{1/4}^d$, set
\[
 K_y(p):=\varphi\big((p_y-y)/s\big)\chi(p_z/s),\qquad
 N_y:=\int K_y\,\dd\Lambda.
\]
We claim that, uniformly in $y\in B_{1/4}^d$,
\begin{equation}\label{local-bary}
 N_y=\kappa s^d+O(k^{-\infty}),\qquad
 \frac{1}{N_y}\int K_y(p)\frac{p_z}{\sqrt a}\,\dd\Lambda(p)
 =g(y)+O(k^{-\infty}).
\end{equation}
Indeed, since $\chi(p_z/s)-\chi(p_z)$ vanishes on $\{|p_z|<s/4\}$ and
is supported in $B_{1/2}^2$, replacing $\chi(p_z/s)$ by $\chi(p_z)$
costs at most $Ck^2a/s^2$ in the mass and $Ck^2\sqrt a/s$ in the
first moment by \eqref{qtilt}; both errors are $O(k^{-\infty})$
because $a=2^{-k}$ and $s=k^{-6}$. For sufficiently large $k$, the
function $p_y\mapsto\varphi((p_y-y)/s)$ is supported in $Y=B_{1/3}^d$
and has $C^2$ norm at most $Cs^{-2}$. Applying \eqref{qmoms} together
with the mean-value property of the harmonic map $g$ therefore gives
\[
 \int K_y(p)\left(1,\frac{p_z}{\sqrt a}\right)\,\dd\Lambda(p)
 =\kappa s^d\big(1,g(y)\big)+O(k^{-\infty}).
\]
Since $\kappa\ge c$, $\|g\|_{L^\infty(Y)}\le Ck$, and $s^{-1}=k^6$,
dividing the second component by $N_y$ yields \eqref{local-bary}.

For $x=(y,z)\in B_{1/4}^d\times B_{s/8}^2$, Jensen's inequality
(applied to the probability measure $N_y^{-1}K_y\,\dd\Lambda$)
and \eqref{local-bary} give
\[
 |z/\sqrt a-g(y)|^2
 \le \frac{C}{as^d}\int K_y(p)|z-p_z|^2\,\dd\Lambda(p)
 +O(k^{-\infty}).
\]
Whenever $x\in B_{1/4}^d\times B_{s/8}^2$ and $K_y(p)>0$, we have
$x\in C_s(p)$ and $p\in B_1$ (for large $k$). Integrating against
$\Lambda$ (using $\Lambda(B_1)\le C$ from \eqref{err}) and applying
Tonelli's theorem bounds the left-hand side of \eqref{qvar} by
\[
 \frac{C}{a^2s^d}
 \int_{B_1}\int_{C_s(p)}|z-p_z|^2e(x)\,\dd x\,\dd\Lambda(p)
 +O(k^{-\infty}).
\]
Applying \eqref{shift} at scale $s$, followed by \eqref{avpin} at
$t=s$, Tonelli's theorem, \eqref{sampleupper}, and \eqref{tilt}, we
obtain (recalling $m=d+2$)
\begin{align*}
 \int_{B_1}\int_{C_s(p)}|z-p_z|^2e(x)\,\dd x\,\dd\Lambda(p)
 &\le Ck^2a^2s^m
  +Cs^2\int_{B_2}\Lambda(B_{4s}(x))|D_yw(x)|^2\,\dd x\\
 &\le Ck^2a^2s^{d+2}.
\end{align*}
Dividing by $a^2s^d$ proves \eqref{qvar}.
\end{proof}

\section{A heat equation estimate for signed sources}\label{signed}

For a unit vector $\mathbf{e}\in\R^m$ and a vector-valued function $P$, define its
directional stress by
\[
 \T_{\mathbf{e}\mathbf{e}}(P):=\T(P)\mathbf{e}\cdot\mathbf{e}=|DP|^2-2|\pt_{\mathbf{e}} P|^2.
\]
The next proposition bounds the negative part of the integrated directional
stress for a vector-valued source $\nu$ in terms
of its total variation and growth; we will apply it away from the plane
$\{z=0\}$, where the total variation is small.

\begin{proposition}[Stress-energy estimate for potentials]\label{heat}
Let $\nu$ be a finite compactly supported vector measure on $\R^m$ satisfying $|\nu|(B_r(x))\le K_0r^{m-2}$ for all balls. If $-\Delta P=\nu$ on $\R^m$ and $DP\in L^2(\R^m)$, then
\[
 \int_{\R^m}\T_{\mathbf{e}\mathbf{e}}(P)\,\dd x\ge
 -C_m\big(K_0|\nu|(\R^m)\big)^{1/2}\|DP\|_2.
\]
\end{proposition}

\begin{proof}
The case $\nu=0$ follows from Liouville's theorem applied to the $L^2$
harmonic field $DP$. Assume $\nu\ne 0$.

\proofstep{Step 1: Heat-flow setup and pointwise bound.}
For $t>0$, set $F:=e^{t\Delta}\nu$, $v:=e^{t\Delta}|\nu|>0$, and
$b:=F/v$, so that $|b|\le 1$. We claim that
\[
 tv(x,t)\le C_m K_0 \qquad\text{for all } x\in\R^m,\; t>0.
\]
Indeed, splitting the heat-kernel integral
\[
 v(x,t)=(4\pi t)^{-m/2}\int_{\R^m} e^{-|x-y|^2/(4t)}\,\dd|\nu|(y)
\]
into the ball $B_{\sqrt t}(x)$ and the dyadic annuli
$A_j:=\{2^j\sqrt t\le |y-x|<2^{j+1}\sqrt t\}$ ($j\ge 0$), and using
$|\nu|(B_r(x))\le K_0 r^{m-2}$, we obtain
\[
 v(x,t)\le C_m t^{-m/2}\Big(K_0 t^{(m-2)/2}
 +\sum_{j=0}^\infty K_0 (2^{j+1}\sqrt t)^{m-2} e^{-4^j/4}\Big)
 \le \frac{C_m K_0}{t}.
\]

\proofstep{Step 2: Energy dissipation for $b$.}
As $F=vb$ and both $F$ and $v$ solve the heat equation, a direct
computation gives $v(\pt_t-\Delta)b=2Dv\cdot Db$, and thus
\[
 (\pt_t-\Delta)(v|b|^2)=-2v|Db|^2.
\]
Because $v|b|^2=|F|^2/v$ and $|b|\le 1$, we have
\[
 |D(v|b|^2)|=|2b\cdot DF-|b|^2 Dv|\le 2|DF|+|Dv|,
 \qquad
 |\pt_t(v|b|^2)|\le 2|\pt_t F|+|\pt_t v|,
\]
both of which have Gaussian spatial decay for each $t>0$. Integrating
over $\R^m\times[t_1,t_2]$ ($0<t_1<t_2<\infty$) and integrating by parts
in space direction therefore yields
\begin{align*}
 \int_{\R^m} v|b|^2(x,t_2)\,\dd x
 +2\int_{t_1}^{t_2}\!\!\int_{\R^m} v|Db|^2\,\dd x\,\dd t
 &=\int_{\R^m} v|b|^2(x,t_1)\,\dd x \\
 &\le\int_{\R^m} v(x,t_1)\,\dd x
 =|\nu|(\R^m).
\end{align*}
Dropping the first term and letting $t_1\to 0$ and $t_2\to\infty$ gives
\begin{equation}\label{heat-diss}
 2\int_0^\infty\!\!\int_{\R^m} v|Db|^2\,\dd x\,\dd t\le |\nu|(\R^m).
\end{equation}

\proofstep{Step 3: Directional derivative estimate.}
Since
\[
 e^{|x|^2/(4t)}v(x,t)
 =(4\pi t)^{-m/2}\int_{\R^m} e^{\frac{x\cdot y}{2t}-\frac{|y|^2}{4t}}\,\dd|\nu|(y)
\]
is a positive integration of exponentials of linear functions of $x$, its
logarithm is convex; in particular,
\[
 \pt_{\mathbf{e}\mathbf{e}}\log v\ge -\frac{1}{2t}.
\]
Moreover, $|F|^2|\pt_{\mathbf{e}}\log v|=|b|^2 v|\pt_{\mathbf{e}}v|\le
v|\pt_{\mathbf{e}}v|$ has Gaussian spatial decay, while
$|\pt_{\mathbf{e}\mathbf{e}}\log v|$ grows at most quadratically in $|x|$
because $\nu$ is compactly supported. Differentiating $F=vb$ as
$\pt_{\mathbf{e}} F=v\pt_{\mathbf{e}} b+F\pt_{\mathbf{e}}\log v$, we obtain
\begin{align*}
 \int_{\R^m}|\pt_{\mathbf{e}} F|^2
 &=\int_{\R^m} v\,\pt_{\mathbf{e}} b\cdot\pt_{\mathbf{e}} F
  +\tfrac12\int_{\R^m}\pt_{\mathbf{e}}(|F|^2)\,\pt_{\mathbf{e}}\log v \\
 &=\int_{\R^m} v\,\pt_{\mathbf{e}} b\cdot\pt_{\mathbf{e}} F
  -\tfrac12\int_{\R^m}|F|^2\pt_{\mathbf{e}\mathbf{e}}\log v
 \\
 &\le\int_{\R^m} v\,\pt_{\mathbf{e}} b\cdot\pt_{\mathbf{e}} F
  +\frac{1}{4t}\int_{\R^m}|F|^2.
\end{align*}

\proofstep{Step 4: Time integration.}
Use the Fourier convention in which $\partial_j$ has symbol $i\xi_j$.
Away from $\xi=0$, the equation $-\Delta P=\nu$ gives
$\widehat{DP}=i\xi\widehat\nu/|\xi|^2$, which determines $\widehat{DP}$
almost everywhere since $DP\in L^2$. By Plancherel's theorem and the
heat multiplier $e^{-t|\xi|^2}$, integrating $e^{-2t|\xi|^2}$ and
$t e^{-2t|\xi|^2}$ in $t\in(0,\infty)$ yields
\begin{equation}\label{heat-norms}
 2\iint |F|^2=\|DP\|_2^2,\qquad
 4\iint t|\pt_{\mathbf{e}} F|^2=\|\pt_{\mathbf{e}} P\|_2^2,
\end{equation}
where the integrals are over $\R^m\times(0,\infty)$. Multiplying the
inequality in Step~3 by $8t$ and integrating in $t$ gives
\[
 8\iint t|\pt_{\mathbf{e}} F|^2-2\iint |F|^2
 \le 8\iint tv\,\pt_{\mathbf{e}} b\cdot\pt_{\mathbf{e}} F.
\]
By \eqref{heat-norms}, the left-hand side equals
$2\|\pt_{\mathbf{e}} P\|_2^2-\|DP\|_2^2=-\int_{\R^m}\T_{\mathbf{e}\mathbf{e}}(P)\,\dd x$.
Applying Cauchy--Schwarz, Step~1 ($tv\le C_m K_0$), \eqref{heat-diss},
and \eqref{heat-norms}, we conclude that
\begin{align*}
 \int_{\R^m}\T_{\mathbf{e}\mathbf{e}}(P)\,\dd x
 &\ge -8\Big(\iint v|Db|^2\Big)^{1/2}
        \Big(\iint t^2 v|\pt_{\mathbf{e}} F|^2\Big)^{1/2} \\
 &\ge -C_m\big(K_0|\nu|(\R^m)\big)^{1/2}
        \Big(\iint t|\pt_{\mathbf{e}} F|^2\Big)^{1/2} \\
 &\ge -C_m\big(K_0|\nu|(\R^m)\big)^{1/2}\|DP\|_2. \qedhere
\end{align*}
\end{proof}

\section{The angular stress and the contradiction}\label{qend}

We return to the maps $W$ of Lemma~\ref{normalization}. We test the
domain variation equation with a normal dilation localized near the
plane $\{z=0\}$, choosing its radial cutoff so that the tangential
energy enters with a non-negative coefficient and the angular stress
is tested away from $\{z=0\}$. In the final domain variation below, we
sum over repeated tangential and normal indices.

\subsection{The logarithmic term and the remainder}
Write $\rho:=|z|$ for the distance from $x=(y,z)$ to the plane
$\{z=0\}$, and set $\rho_0:=k^{-20}$. Fix a non-negative, nonzero
cutoff $\eta\in C_c^\infty(B_{1/4}^d)$. For $\rho>0$, let
$e_\theta:=(0,-z_2,z_1)/\rho$ be the unit angular vector in the
normal plane, and write $\T_{\theta\theta}:=\T_{e_\theta e_\theta}$.

To motivate the choice of the radial profile $\zeta$, consider a
normal dilation of the form $X=(0,\eta(y)\zeta(\rho)z)$. In the
domain variation, its normal derivatives contribute
\[
 2\eta(\rho\zeta)'|D_y W|^2
 +\eta(-\rho\zeta')\T_{\theta\theta}(W).
\]
We therefore want $\zeta$ to be non-increasing and $\rho\zeta$ to be
non-decreasing, so that both coefficients are non-negative. Taking
$\zeta=1$ on $[0,t\rho_0]$ retains the full tangential energy there;
beyond $t\rho_0$, setting $\rho\zeta=t\rho_0$ makes the tangential
coefficient vanish while keeping $-\rho\zeta'=\zeta$. This leads to
the profile $\rho\mapsto\min\{1,t\rho_0/\rho\}$.

We smooth the transition by averaging over $t\in(1,2)$. Choose a
non-negative $\vartheta\in C_c^\infty((1,2))$ with unit integral and
define
\[
 \zeta(\rho):=\int_1^2\min\{1,t\rho_0/\rho\}\vartheta(t)\,\dd t
 \quad(\rho>0),\qquad \zeta(0):=1.
\]
Then $\zeta\in C^\infty([0,\infty))$, $\zeta=1$ on $[0,\rho_0]$,
$0\le-\rho\zeta'\le\zeta$ everywhere, and
$\zeta(\rho)\le 2\rho_0/\rho$ for all $\rho>0$. Using the radial
cutoff $\chi$ from Section~\ref{quant}, we set
\[
 \psi:=\chi\zeta,\qquad \Psi:=\eta\chi(-\rho\zeta').
\]
The localized dilation is then $X:=(0,\eta\psi z)$, and the angular
stress weight $\Psi$ is non-negative and vanishes on
$\{\rho\le\rho_0\}$.

Finally, choose an open set $\mathcal U$ such that
\[
 \spt\eta\times\spt\chi\subset\mathcal U
 \Subset B_{1/3}^d\times B_{1/2}^2,
\]
together with a cutoff $\xi\in C_c^\infty(B_{1/3}^d\times B_{1/2}^2)$
equal to $1$ on a neighborhood of $\overline{\mathcal U}$, and let
$\Gamma$ denote the fundamental solution of $-\Delta$ in $\R^m$. We
use $\Gamma$ to split off the logarithmic term forced by
\eqref{logprofile}, and then apply Proposition~\ref{heat} to bound
from below the angular stress of the remaining potential away from
$\{z=0\}$.

\begin{lemma}\label{lem:rem}
Define
\[
 q:=-\Gamma*\big[\xi(\Delta W-2\pi\gamma\,\Pi_0)\big],
 \qquad h:=W-\gamma\log\rho-q.
\]
Then $h$ is harmonic on a neighborhood of $\overline{\mathcal U}$ and
$\|h\|_{C^2(\mathcal U)}\le Ck$. Away from $\{z=0\}$, we have
\begin{equation}\label{smallq}
 \|Dq\|_{L^2(\mathcal U\cap\{\rho>\rho_0/4\})}\le Ck/\rho_0,\qquad
 \|q\|_{L^2(\mathcal U\cap\{\rho>\rho_0/2\})}=O(k^{-\infty}).
\end{equation}
Moreover, as $k\to\infty$,
\begin{equation}\label{remstress}
 \int \Psi\,\T_{\theta\theta}(q)\,\dd x\ge -o(1).
\end{equation}
\end{lemma}

\begin{proof}
\proofstep{Step 1: Estimates away from $\{z=0\}$.}
Fix open sets $\mathcal U',\mathcal U''$ such that
$\mathcal U\Subset\mathcal U'\Subset\mathcal U''\Subset\{\xi=1\}^\circ$.
Since $\xi=1$ on $\mathcal U''$, the identities
$-\Delta\Gamma=\delta_0$ and $\Delta(\gamma\log\rho)=2\pi\gamma\,\Pi_0$
yield $\Delta h=0$ on $\mathcal U''$. For any
$\phi\in C_c^\infty(\mathcal U'')$, transferring derivatives of
$\Gamma*\phi$ onto $\phi$ and using the local integrability of $\Gamma$
gives $\|\xi(\Gamma*\phi)\|_{C^2}\le C\|\phi\|_{C^2}$, so
\eqref{logprofile} implies
\[
 |\langle q,\phi\rangle|
 =|\langle\Delta W-2\pi\gamma\,\Pi_0,\xi(\Gamma*\phi)\rangle|
 \le C(a^{1/4}+k^2\sqrt a)\|\phi\|_{C^2}.
\]
Let $\theta_r$ be a standard radial mollifier at a fixed scale
$0<r<\operatorname{dist}(\mathcal U',\partial\mathcal U'')$. By the
mean-value property for the harmonic function $h$ on $\mathcal U''$, we
have $h=h*\theta_r$ on $\mathcal U'$, and hence
$D^\alpha h(x)=\langle h,(D^\alpha\theta_r)(x-\cdot)\rangle$ for every
$x\in\mathcal U'$ and $|\alpha|\le 2$. Writing $h=W-\gamma\log\rho-q$
and combining the distributional bound on $q$ with \eqref{qhardy} and
the local integrability of $\log\rho$, we obtain
$\|h\|_{C^2(\mathcal U')}\le Ck$.

Since $q=W-\gamma\log\rho-h$, removing the weight $\rho^2$ in
\eqref{qhardy} on $\mathcal U'\cap\{\rho>\rho_0/4\}$ at a cost of
$16/\rho_0^2$ and using $\|h\|_{C^2(\mathcal U')}\le Ck$ together with
$|D\log\rho|=\rho^{-1}$ yields
\[
 \|Dq\|_{L^2(\mathcal U'\cap\{\rho>\rho_0/4\})}\le Ck/\rho_0.
\]
Now let $\theta_\tau$ be the same mollifier at scale $\tau:=k^{-N}$
with $N>24$. For sufficiently large $k$, we have $\tau<\rho_0/4$ and
the $\tau$-neighborhood of $\mathcal U\cap\{\rho>\rho_0/2\}$ lies in
$\mathcal U'\cap\{\rho>\rho_0/4\}$. On
$\mathcal U\cap\{\rho>\rho_0/2\}$, the distributional bound gives
\[
 \|q*\theta_\tau\|_{L^\infty(\mathcal U\cap\{\rho>\rho_0/2\})}
 \le C(a^{1/4}+k^2\sqrt a)\tau^{-m-2},
\]
while the gradient bound gives
\[
 \|q-q*\theta_\tau\|_{L^2(\mathcal U\cap\{\rho>\rho_0/2\})}
 \le C\tau\|Dq\|_{L^2(\mathcal U'\cap\{\rho>\rho_0/4\})}
 \le C\tau k/\rho_0=Ck^{21-N}.
\]
Since $a^{1/4}+k^2\sqrt a=O(k^{-\infty})$, the triangle inequality and
the boundedness of $\mathcal U$ give
$\|q\|_{L^2(\mathcal U\cap\{\rho>\rho_0/2\})}\le Ck^{21-N}$ for large
$k$. As $N>24$ is arbitrary, \eqref{smallq} follows.

\proofstep{Step 2: Growth of a localized source.}
Let $\varphi\in C_c^\infty(\mathcal U\cap\{\rho>\rho_0/2\})$ be
non-negative with $\|\varphi\|_{C^2}\le k^{N_0}$ for a fixed $N_0$,
and set $\nu:=\varphi\Delta W$. We claim that
\[
 |\nu|(\R^m)=O(k^{-\infty}),\qquad
 |\nu|(B_r(x))\le Ck^C r^d \qquad (x\in\R^m,\ r>0),
\]
where the constants may depend on $N_0$. Since
$\Delta W_i=\sigma_i-\sigma_{i-1}$ within each list, we have
$|\nu|\le 2\varphi\sum_\beta\sigma_\beta$. Because $\varphi$ vanishes
on a neighborhood of $\{z=0\}$, we have $\langle\Pi_0,\varphi\rangle=0$,
so \eqref{qsig} gives
\[
 \int\varphi\,\dd\sigma_\beta
 =\langle\sigma_\beta-c_\beta\kappa\Pi_0,\varphi\rangle
 \le C(a^{1/4}+k^2\sqrt a)\|\varphi\|_{C^2}=O(k^{-\infty}).
\]
Summing over $\beta$ proves the total mass bound.

Now fix $x_0\in\spt\varphi$ and $0<r<\rho_0/64$. Since $\rho>\rho_0/4$
on $B_{\rho_0/8}(x_0)$, monotonicity \eqref{mono} and \eqref{qtilt}
yield
\[
 r^{-d}\int_{B_{2r}(x_0)}|DW|^2\,\dd x
 \le C\rho_0^{-d}\int_{B_{\rho_0/8}(x_0)}|DW|^2\,\dd x
 \le Ck^2\rho_0^{-d-2}.
\]
For each $\beta$, the measure $\sigma_\beta$ is the Laplacian of the
sum of the corresponding entries of $W$. Testing against a smooth
cutoff equal to $1$ on $B_r(x_0)$, supported in $B_{2r}(x_0)$, and
with gradient bounded by $C/r$, then integrating by parts and
applying Cauchy--Schwarz (using $m=d+2$), gives
\[
 \sigma_\beta(B_r(x_0))
 \le Cr^{d/2}\left(\int_{B_{2r}(x_0)}|DW|^2\,\dd x\right)^{1/2}
 \le Ck\,\rho_0^{-(d+2)/2}r^d.
\]
Summing over $\beta$ and multiplying by
$\|\varphi\|_{L^\infty}\le k^{N_0}$ yields
$|\nu|(B_r(x_0))\le Ck^C r^d$ (since $\rho_0=k^{-20}$). For
$r\ge\rho_0/64$, the same bound follows immediately from
$|\nu|(\R^m)=O(k^{-\infty})$. Finally, any ball $B_r(x)$ either is
disjoint from $\spt\varphi$ (in which case $|\nu|(B_r(x))=0$) or is
contained in $B_{2r}(x_0)$ for some $x_0\in\spt\varphi$, which yields
the claimed growth bound for all $x\in\R^m$ and $r>0$.

\proofstep{Step 3: A finite-energy potential.}
Since $\spt\varphi\subset\mathcal U\cap\{\rho>\rho_0/2\}$, we have
$\xi=1$ and $\Pi_0=0$ on a neighborhood of $\spt\varphi$, and hence
$\Delta q=\Delta W$ there. Extending $\varphi q$ by zero to $\R^m$
gives $\varphi q\in W^{1,2}(\R^m;\R^{nQ})$ by \eqref{smallq}, with
\[
 \Delta(\varphi q)=\nu+F_\varphi,\qquad
 F_\varphi:=2\diver(qD\varphi)-q\Delta\varphi.
\]
For any $\Phi\in C_c^\infty(\R^m;\R^{nQ})$, integrating the first term
of $\langle F_\varphi,\Phi\rangle$ by parts and applying
Cauchy--Schwarz gives
\[
 |\langle F_\varphi,\Phi\rangle|
 \le C\|\varphi\|_{C^2}
  \|q\|_{L^2(\mathcal U\cap\{\rho>\rho_0/2\})}\|D\Phi\|_2,
\]
since on the fixed bounded set $\mathcal U$ we have
$\|\Phi\|_{L^2(\mathcal U)}\le C\|\Phi\|_{L^{2m/(m-2)}(\R^m)}\le C\|D\Phi\|_2$
by H\"older's and Sobolev's inequalities (as $m=d+2\ge 3$). Let
$\dot H^1(\R^m;\R^{nQ})$ denote the completion of
$C_c^\infty(\R^m;\R^{nQ})$ under the $L^2(\R^m)$ norm $\|D\Phi\|_2$.
By the Riesz representation theorem, there exists a unique
$Z\in\dot H^1(\R^m;\R^{nQ})$ solving $\Delta Z=F_\varphi$ in the sense
of distributions, and it satisfies $\|DZ\|_2=O(k^{-\infty})$ by
\eqref{smallq} and $\|\varphi\|_{C^2}\le k^{N_0}$.

Setting $P:=Z-\varphi q\in\dot H^1(\R^m;\R^{nQ})$, we obtain
\[
 -\Delta P=\nu,\qquad
 \|DP+\varphi Dq\|_2\le\|DZ\|_2+\|qD\varphi\|_2=O(k^{-\infty}).
\]
In particular, both $\|\varphi Dq\|_2$ and $\|DP\|_2$ grow at most
polynomially in $k$ by \eqref{smallq}. Applying Proposition~\ref{heat}
to $P$ (using the bounds on $\nu$ from Step~2) together with
Cauchy--Schwarz for the difference of the quadratic forms
$\T_{\mathbf{e}\mathbf{e}}(P)$ and $\varphi^2\T_{\mathbf{e}\mathbf{e}}(q)$
now gives, uniformly over constant unit vectors $\mathbf{e}\in\R^m$,
\begin{equation}\label{fixed-stress}
 \int\varphi^2\T_{\mathbf{e}\mathbf{e}}(q)\,\dd x\ge -O(k^{-\infty}).
\end{equation}

\proofstep{Step 4: The angular direction.}
Choose $\varphi_0\in C_c^\infty(B_1)$ with $\varphi_0\ge 0$ and
$\|\varphi_0\|_2=1$, and set $\tau_0:=\rho_0^5$. For each
$x'\in\spt\Psi$, take $\mathbf{e}:=e_\theta(x')$ and
\[
 \varphi_{x'}(x):=\tau_0^{-m/2}\varphi_0\big((x-x')/\tau_0\big).
\]
Since $\spt\Psi\Subset\mathcal U$, $\rho(x')\ge\rho_0$ on $\spt\Psi$,
and $\tau_0=o(\rho_0)$, the functions $\varphi_{x'}$ satisfy the
support and $C^2$ bounds of Steps~2--3 uniformly in $x'\in\spt\Psi$
for all sufficiently large $k$ (with a fixed $N_0=N_0(m)$).

Applying \eqref{fixed-stress} to $\varphi_{x'}$ and integrating
against $\Psi(x')\,\dd x'$ (noting that $\int\Psi\,\dd x'\le C$)
yields a lower bound of $-O(k^{-\infty})$ for the integral in which
the matrix
\[
 \mathcal M(x):=\Psi(x)\big(I_m-2e_\theta(x)\otimes e_\theta(x)\big)
\]
in $\Psi\,\T_{\theta\theta}(q)$ is replaced by its convolution
$\mathcal M_\tau:=\mathcal M*\big(\tau_0^{-m}\varphi_0^2(\,\cdot\,/\tau_0)\big)$.
Because $\vartheta\in C_c^\infty((1,2))$, the derivative $\zeta'$
vanishes identically on a neighborhood of $[0,\rho_0]$, so
$\mathcal M$ extends smoothly by zero across $\{z=0\}$. Extending
$\vartheta$ by zero outside $(1,2)$, differentiating
\[
 -\rho\zeta'(\rho)=\int_1^{\rho/\rho_0}\frac{t\rho_0}{\rho}\,\vartheta(t)\,\dd t
 \qquad (\rho\ge\rho_0),
\]
and using $|De_\theta|\le C/\rho_0$ on $\spt\Psi$ gives
$|D\mathcal M|\le C/\rho_0$ on $\R^m$. Hence
$\|\mathcal M-\mathcal M_\tau\|_{L^\infty}\le C\tau_0\rho_0^{-1}$,
and since $\spt(\mathcal M-\mathcal M_\tau)\subset\mathcal U\cap\{\rho>\rho_0/4\}$
for large $k$, \eqref{smallq} bounds the resulting change in the
integral by
\[
 C\tau_0\rho_0^{-1}\int_{\mathcal U\cap\{\rho>\rho_0/4\}}|Dq|^2\,\dd x
 \le C\tau_0\rho_0^{-3}k^2
 =Ck^2\rho_0^2=o(1).
\]
Thus \eqref{remstress} holds.
\end{proof}

\subsection{The angular flux}
The logarithmic term contributes a strictly positive angular flux,
while the remaining terms reduce this flux by at most $o(1)$.

\begin{proposition}\label{prop:flux}
As $k\to\infty$, we have
\begin{equation}\label{flux}
 \int \Psi\,\T_{\theta\theta}(W)\,\dd x
 \ge 2\pi|\gamma|^2\int\eta\,\dd y - o(1).
\end{equation}
\end{proposition}

\begin{proof}
Set $W_0:=\gamma\log\rho+h$, so that $W=W_0+q$ by
Lemma~\ref{lem:rem}. With the symmetric matrix $\mathcal M$ from
Step~4 of the proof of Lemma~\ref{lem:rem} and summation over all
domain indices, we expand
\[
 \int\Psi\,\T_{\theta\theta}(W)\,\dd x
 =\int\Psi\,\T_{\theta\theta}(W_0)\,\dd x
  +\int\Psi\,\T_{\theta\theta}(q)\,\dd x
  +2\int\mathcal M_{ij}\pt_i q\cdot\pt_j W_0\,\dd x.
\]
Since $\spt\mathcal M\subset\mathcal U\cap\{\rho\ge\rho_0\}$,
$W_0$ is smooth on $\mathcal U\cap\{\rho>0\}$, and
$q\in W^{1,2}(\mathcal U\cap\{\rho>\rho_0/4\})$ by \eqref{smallq},
integrating by parts gives
\[
 2\int\mathcal M_{ij}\pt_i q\cdot\pt_j W_0\,\dd x
 =-2\int q\cdot\pt_i(\mathcal M_{ij}\pt_j W_0)\,\dd x
 =O(k^{-\infty}),
\]
because $\|\pt_i(\mathcal M_{ij}\pt_j W_0)\|_{L^2}$ grows at most
polynomially in $k$ (by $|D\mathcal M|\le C/\rho_0$,
$\|h\|_{C^2(\mathcal U)}\le Ck$, and $\rho\ge\rho_0$ on
$\spt\mathcal M$), so Cauchy--Schwarz and \eqref{smallq} apply.

Since $\pt_{e_\theta}\log\rho=0$, $|D\log\rho|=\rho^{-1}$, and
$\|h\|_{C^2(\mathcal U)}\le Ck$, we have on $\mathcal U\cap\{\rho>0\}$
\[
 \T_{\theta\theta}(W_0)
 =\frac{|\gamma|^2}{\rho^2}+O\Big(\frac{k}{\rho}+k^2\Big).
\]
Integrating in polar coordinates in $z$, the leading term contributes
\[
 2\pi|\gamma|^2\int_{B_{1/4}^d}\eta\,\dd y
 \int_0^\infty\chi(\rho)(-\zeta'(\rho))\,\dd\rho.
\]
Integrating by parts in $\rho$ and using $\chi(0)=\zeta(0)=1$
together with $\zeta(\rho)\le 2\rho_0/\rho$ on $\spt\chi'$, we obtain
$\int_0^\infty\chi(-\zeta')\,\dd\rho=1+O(\rho_0)$. Moreover, since
$0\le-\rho\zeta'(\rho)\le 2\rho_0/\rho$ on $\spt\Psi\subset\{\rho\ge\rho_0\}$,
the error term integrates against $\Psi$ to
$O\big(\rho_0(k|\log\rho_0|+k^2)\big)=o(1)$. Combining these bounds
with \eqref{remstress} yields \eqref{flux}.
\end{proof}

\subsection{Proof of Proposition~\ref{sep}}
\begin{proof}[Proof of Proposition~\ref{sep}]
\textbf{Step 1: Testing the domain variation.}
The normalized map $W$ has stress $\T(W)=a^{-2}\T(w)$. In its
domain variation equation, take $X=(0,\eta\psi z)$. Write $e_\rho:=(0,z/\rho)$
and $\T_{\rho\rho}:=\T_{e_\rho e_\rho}$. The normal block of the
derivative of $X$ contributes
\[
 \eta\psi(\T_{\rho\rho}+\T_{\theta\theta})
    +\eta\rho\psi'\T_{\rho\rho}
 =2\eta(\psi+\rho\psi')|D_yW|^2-\eta\rho\psi'\T_{\theta\theta},
\]
where the stress is evaluated at $W$. The terms with $\chi'$ are
$O(k^2\rho_0)$ after integration, since $\zeta\le8\rho_0$ on $\spt\chi'$ and
\eqref{qhardy} bounds the energy there by $Ck^2$. It follows that
\begin{align*}
 0={}&2\int\eta(\psi+\rho\psi')|D_y W|^2\,\dd x
       +\int \Psi\,\T_{\theta\theta}(W)\,\dd x\\
    &-2\int\psi(D\eta\cdot D_y W)\cdot(z\cdot D_z W)\,\dd x+O(k^2\rho_0).
\end{align*}
Up to the $O(k^2\rho_0)$ contribution of $D\chi$, the first integral dominates $2\int_{\{\rho<\rho_0\}}\eta|D_y W|^2\,\dd x$, because $\zeta+\rho\zeta'\ge 0$ everywhere and $\psi=1$ on $\{\rho<\rho_0\}$.

\proofstep{Step 2: The mixed term.}
In the mixed term
$-2\int\psi(D\eta\cdot D_y W)\cdot(z\cdot D_z W)\,\dd x$, we first
replace $z$ by $\sqrt a\,g(y)$. On $\{\rho<s/8\}$, the identity
\[
 |z-\sqrt a\,g|^2|DW|^2\,\dd x=|z/\sqrt a-g|^2\,\dd\Lambda
\]
allows us to apply Lemma~\ref{lem:var}. On $\{\rho\ge s/8\}$, we have
$\psi\le 16\rho_0/s$ and $\sqrt a\,|g|\le Ck\sqrt a=o(s)$, so that
$|z-\sqrt a\,g|\le 2\rho$ for large $k$. Using $0\le\psi\le 1$ and
\eqref{qhardy}, we obtain
\[
 \int_{B_{1/4}^d\times B_{1/2}^2}\psi\,|z-\sqrt a\,g|^2|DW|^2\,\dd x
 \le Ck^2(s^2+\rho_0/s)=o(k^{-2}).
\]
Since $\psi^2\le\psi$ and $\|D_y W\|_{L^2(C_{1/2})}\le Ck$,
Cauchy--Schwarz shows that replacing $z$ by $\sqrt a\,g(y)$ changes
the mixed term by $o(1)$.

In the definitions of $J$ and $U$ in \eqref{moment-def}, we may
replace $\chi$ by either $\psi$ or $\mathbf{1}_{\{\rho<\rho_0\}}$.
Indeed, for large $k$ these cutoffs agree on $\{\rho<\rho_0\}$, so
their differences are supported in $\{\rho\ge\rho_0\}$. By
\eqref{qtilt}, the resulting $L^1(B_{1/4}^d)$ errors are bounded,
respectively, by
\[
 \frac{C}{a^{3/2}\rho_0}\|D_y w\|_2\|\rho D_z w\|_2
 \le\frac{Ck^2\sqrt a}{\rho_0},\qquad
 \frac{C}{a\rho_0^2}\|\rho D_z w\|_2^2\le\frac{Ck^2 a}{\rho_0^2},
\]
with the $L^2$ norms taken on $C_{1/2}$. Both errors are
$O(k^{-\infty})$, and hence remain $O(k^{-\infty})$ after
multiplication by any fixed power of $k$. Since
$\|\pt_i\eta\,g_\alpha\|_{C^3(Y)}\le Ck$, replacing $\psi$ by $\chi$
(via $Dw=a\,DW$ and the $L^1$ bound above), testing \eqref{qmoms},
and integrating by parts using the harmonicity of $g$ show that the
mixed term equals
\[
 -2\int\pt_i\eta\,g_\alpha J_{i\alpha}\,\dd y+o(1)
 =\kappa\int\pt_i\eta\,g_\alpha\pt_i g_\alpha\,\dd y+o(1)
 =-\kappa\int\eta|D_y g|^2\,\dd y+o(1).
\]

\proofstep{Step 3: The tangential energy and contradiction.}
On $\{\rho<\rho_0\}$, we complete the square using
\[
 \sum_i\left|\pt_i W+\sqrt a\sum_{\alpha=1}^2
 \pt_i g_\alpha\,\pt_\alpha W\right|^2\ge 0.
\]
Multiplying by $2\eta$, integrating over $\{\rho<\rho_0\}$, replacing
$\mathbf{1}_{\{\rho<\rho_0\}}$ by $\chi$ via the $L^1$ error bounds of
Step~2, and applying \eqref{qmoms} (noting that
$\|\eta\pt_i g_\alpha\|_{C^3(Y)}\le Ck$ and
$\|\eta\pt_i g_\alpha\pt_i g_{\alpha'}\|_{C^2(Y)}\le Ck^2$) give
\begin{align*}
 2\int_{\{\rho<\rho_0\}}\eta|D_y W|^2\,\dd x
 &\ge -4\int\eta\,\pt_i g_\alpha J_{i\alpha}\,\dd y
      -2\int\eta\,\pt_i g_\alpha\pt_i g_{\alpha'} U_{\alpha\alpha'}\,\dd y+o(1)\\
 &=\kappa\int\eta|D_y g|^2\,\dd y+o(1).
\end{align*}
Substituting this lower bound, Step~2, and Proposition~\ref{prop:flux}
into the identity of Step~1, we see that the two
$\kappa\int\eta|D_y g|^2\,\dd y$ contributions cancel, leaving
\[
 0\ge 2\pi|\gamma|^2\int\eta\,\dd y-o(1).
\]
Since $\int\eta\,\dd y>0$, this contradicts \eqref{logprofile} for
sufficiently large $k$.
\end{proof}

\section{H\"older regularity and the singular set}\label{induction}

\subsection{Proof of the H\"older estimate}

We measure the complexity of a family $f=(f^b)_b$ by $Q-\#\{\text{factors}\}$.
Both splitting a factor across a uniform gap and subtracting its harmonic barycenter
preserve the variational equations.

\begin{lemma}\label{lem:split-center}
Let $f=(f^b)_b$ satisfy \eqref{eq:outer} and \eqref{eq:inner}
on a ball $B$.
\begin{enumerate}
\item[(i)] Fix a bounded factor $f^b$, a unit vector $\ell$,
and an index $1\le i<Q_b$. Suppose that the ordered projections
$u_1\ge\cdots\ge u_{Q_b}$ of $f^b$ along $\ell$ satisfy
\[
 u_i(x)-u_{i+1}(x)\ge c \qquad (x\in B)
\]
for some constant $c>0$. Let $f^+$ consist of the $i$ sheets with
the largest projections and $f^-$ of the remaining $Q_b-i$ sheets.
Replacing $f^b$ by $f^+$ and $f^-$ yields a Sobolev family
$\tilde f$ whose complexity is one less than that of $f$. Each
new factor $f^\pm$ satisfies \eqref{eq:outer}, and $\tilde f$
satisfies \eqref{eq:inner} on $B$. Moreover,
\[
 \G(f(x),f(y))\le \G(\tilde f(x),\tilde f(y))
 \qquad (x,y\in B).
\]

\item[(ii)] For each $b$, the barycenter
\[
 h_b:=\frac{1}{Q_b}\sum_{j=1}^{Q_b}f_j^b
\]
is harmonic on $B$. Translating every sheet of each factor $f^b$
by $-h_b$ yields an average-free family that again satisfies
\eqref{eq:outer} and \eqref{eq:inner} on $B$.
\end{enumerate}
\end{lemma}

\begin{proof}
The splitting argument is motivated by the proof of
\cite[Prop.~6.1]{HS}; here the uniform gap supplied by
Proposition~\ref{sep} allows us to split the sheets before continuity
is established.

For (i), let $A$ and $B'$ be two configurations in the range of $f^b$,
and write $u_1\ge\cdots\ge u_{Q_b}$ and $v_1\ge\cdots\ge v_{Q_b}$ for
their ordered projections along $\ell$. Each upper group consists of
$i$ sheets. Thus, if a matching pairs an upper sheet of $A$ with a
lower sheet of $B'$, it must also pair a lower sheet of $A$ with an
upper sheet of $B'$. Writing the corresponding pairs of projections as
$(u_r,v_s)$ and $(u_{r'},v_{s'})$ (with $r,s'\le i$ and
$r',s\ge i+1$), we have
\[
 (u_r-v_s)+(v_{s'}-u_{r'})
 =(u_r-u_{r'})+(v_{s'}-v_s)\ge 2c,
\]
and hence $(u_r-v_s)^2+(v_{s'}-u_{r'})^2\ge 2c^2$. Since orthogonal
projection along $\ell$ does not increase distances, these two pairs
alone contribute at least $2c^2$ to the squared matching cost.
Consequently, whenever $\G(A,B')<\sqrt{2}\,c$, every optimal matching
respects the split, so the distance between the split configurations
equals $\G(A,B')$. When $\G(A,B')\ge\sqrt{2}\,c$, the ratio of the
split distance to $\G(A,B')$ is bounded because $f^b$ is bounded. The
splitting map is therefore Lipschitz on the range of $f^b$, so $f^+$
and $f^-$ are Sobolev. Moreover, every matching of the split
configurations is admissible for the original ones, which gives the
asserted distance inequality.

To verify \eqref{eq:inner}, choose an absolutely continuous selection
of $f^b$ along almost every line parallel to a fixed unit direction.
Because the gap persists along almost every such line, continuity keeps
each selected sheet in the same group, so splitting merely regroups
the terms in the sum of squared directional derivatives. By
polarization, the total stress-energy tensor is unchanged, and hence
$\tilde f$ satisfies \eqref{eq:inner}.

For \eqref{eq:outer}, we localize the test field to one group at a
time. Since the ordered projections $u_i,u_{i+1}$ belong to
$W^{1,2}(B)$, their midpoint $t:=(u_i+u_{i+1})/2$ also lies in
$W^{1,2}(B)$. Every upper sheet satisfies $v\cdot\ell-t(x)\ge c/2$,
whereas every lower sheet satisfies $v\cdot\ell-t(x)\le -c/2$. Choose
a smooth cutoff $\theta\in C^\infty(\R)$ equal to $0$ on
$(-\infty,-c/3]$ and to $1$ on $[c/3,\infty)$. Multiplying an outer
test field $\Phi(x,v)$ by $\theta(v\cdot\ell-t(x))$ thus selects the
upper group, while $\theta'(v\cdot\ell-t(x))$ vanishes on every sheet.

To justify this test, approximate $t$ strongly in $W^{1,2}_{\loc}(B)$
and a.e.\ by smooth functions $t_j$, and test \eqref{eq:outer} for
$f^b$ with $\Psi_j(x,v):=\theta(v\cdot\ell-t_j(x))\Phi(x,v)$. On each
sheet $v=f_\alpha^b(x)$, the factors $\theta(v\cdot\ell-t_j)$ are
uniformly bounded and converge a.e.\ to $1$ on $f^+$ and to $0$ on
$f^-$, while the factors $\theta'(v\cdot\ell-t_j)$ are uniformly
bounded and converge to $0$ a.e. In $D_x(\Psi_j(x,v))$, the terms
involving $\theta'(v\cdot\ell-t_j)D_x(v\cdot\ell)$ therefore vanish in
$L^2_{\loc}$ by dominated convergence, and those involving
$\theta'(v\cdot\ell-t_j)Dt_j$ vanish in $L^2_{\loc}$ by the strong
$L^2_{\loc}$ convergence $Dt_j\to Dt$ together with dominated
convergence applied to $Dt$. Passing to the limit $j\to\infty$ yields
\eqref{eq:outer} for $f^+$, and replacing $\theta$ by $1-\theta$ gives
\eqref{eq:outer} for $f^-$.

For (ii), testing \eqref{eq:outer} with vector fields independent of
$v$ shows that each barycenter $h_b$ is harmonic on $B$, and
translating each factor $f^b$ by $-h_b$ preserves \eqref{eq:outer}
factor by factor as in \cite[Lemmas~2.1 and~2.3]{HS}. Because
$\sum_{j=1}^{Q_b} D(f_j^b-h_b)=0$ a.e., the cross terms vanish and the
stress-energy tensor splits as $\T(f^b)=\T(f^b-h_b)+Q_b\T(h_b)$ in
every dimension $m\ge 2$. Since each $h_b$ is smooth and harmonic on
$B$, we have $\diver\T(h_b)=0$; summing over $b$ therefore shows that
the average-free family satisfies \eqref{eq:inner}.
\end{proof}

For an average-free family, a small relative drop in the mean-square
height forces a split.

\begin{lemma}\label{lem:height-split}
Let $f$ be an average-free family satisfying \eqref{eq:outer} and
\eqref{eq:inner} on $B_1$ with $\|f\|_{L^2(B_1)}=1$. Fix
$x\in B_{1/2}$ and set $H(r):=\av_{B_r(x)}|f|^2$ for $0<r\le 1/2$.
\begin{enumerate}
\item[\textup{(i)}] For every $0<r\le 1/4$,
\[
 r^{-d}\E(B_{r/2}(x))\le C_m\big(H(r)-H(r/2)\big).
\]
\item[\textup{(ii)}] There exists a constant
$\delta=\delta(m,n,Q)\in(0,1)$ such that if $0<r\le 1/4$, $H(r)>0$,
and $H(r/2)>(1-\delta)H(r)$, then $f$ splits on $B_{r/8}(x)$ into a
Sobolev family of strictly smaller complexity satisfying
\eqref{eq:outer} and \eqref{eq:inner} on $B_{r/8}(x)$.
\end{enumerate}
\end{lemma}

\begin{proof}
Part~(i) is the lower bound in \eqref{mean-bounds} applied to
$u=|f|^2$, since $\Delta |f|^2=2\E$.

For \textup{(ii)}, set $\tilde f(y):=H(r)^{-1/2}f(x+ry)$ on $B_1$.
Then $\tilde f$ is an average-free family satisfying \eqref{eq:outer} and
\eqref{eq:inner} on $B_1$ with $\av_{B_1}|\tilde f|^2=1$. On
$B_{1/2}$, the family $\tilde f$ is uniformly bounded by
subharmonicity of $|\tilde f|^2$, has mean square
$\av_{B_{1/2}}|\tilde f|^2>1-\delta$, and satisfies
$\int_{B_{1/2}}|D\tilde f|^2\,\dd y\le C_m\delta$ by \textup{(i)}.
Let $\tilde w$ denote the vector of ordered coordinate projections of
$\tilde f$. Since $|\tilde w|=|\tilde f|$ and
$|D\tilde w|\le|D\tilde f|$ a.e., Poincar\'e's inequality gives
\[
 \Big|\av_{B_{1/2}}\tilde w\Big|^2
 =\av_{B_{1/2}}|\tilde f|^2
  -\av_{B_{1/2}}\Big|\tilde w-\av_{B_{1/2}}\tilde w\Big|^2
 \ge 1-C_m\delta.
\]
Hence, for $\delta$ sufficiently small, at least one of the $nQ$
entries of $\av_{B_{1/2}}\tilde w$ has absolute value at least
$(2nQ)^{-1/2}$. In any average-free ordered list, each mean entry is
bounded in absolute value by the difference between the largest and
smallest mean entries, which equals the sum of the mean adjacent
gaps. Consequently, some adjacent gap in the corresponding factor and
coordinate direction has average on $B_{1/2}$ at least $c(n,Q)>0$.
For $\delta=\delta(m,n,Q)>0$ sufficiently small,
Proposition~\ref{sep} applied on $B_{1/2}$ produces a uniform gap on
$B_{1/8}$, hence on $B_{r/8}(x)$ in the original variables, and
Lemma~\ref{lem:split-center}\textup{(i)} yields the desired split.
\end{proof}

\begin{proof}[Proof of Theorem~\ref{main}]
We induct on the complexity $Q-\#\{\text{factors}\}$. When the
complexity is zero, every factor is a single-valued harmonic map and
the estimate is classical. By Lemma~\ref{lem:split-center}\textup{(ii)},
subtracting each barycenter $h_b$ from $f^b$ yields an average-free family
satisfying \eqref{eq:outer} and \eqref{eq:inner} whose $L^2$ norm on
$B_1$ is at most $\|f\|_{L^2(B_1)}$, while
$(\sum_b Q_b\|h_b\|_{L^2(B_1)}^2)^{1/2}\le\|f\|_{L^2(B_1)}$. Since
the contribution of the barycenters to $\G(f(x),f(y))$ is at most
$(\sum_b Q_b|h_b(x)-h_b(y)|^2)^{1/2}$, which is controlled by
interior estimates for harmonic functions, we may assume that $f$ is
average-free. If $f\equiv 0$, there is nothing to prove; otherwise, we
rescale so that $\|f\|_{L^2(B_1)}=1$.

Let $\delta$ be as in Lemma~\ref{lem:height-split}, and let $\alpha'$
be the H\"older exponent for families of strictly smaller complexity.
Set $2^{-2\alpha_0}:=1-\delta$ and $\alpha:=\min\{\alpha',\alpha_0\}$.
Fix $x,y\in B_{1/2}$ with $0<t:=|x-y|\le 1/128$, and write
$H(r):=\av_{B_r(x)}|f|^2$. Starting at $r=1/4$ (note that
$16t\le 1/8<1/4$), repeatedly halve $r$ while both $r>16t$ and
$H(r/2)\le(1-\delta)H(r)$. At the stopping radius $r$, we have
$H(r)\le Cr^{2\alpha_0}$ since $H(1/4)\le C$.

If $r\le 16t$, then $r>8t$, and hence $B_{r/2}(y)\subset B_r(x)$
(since $t+r/2<5r/8$). By the mean-value inequality for the subharmonic
function $|f|^2$ on $B_{r/2}(x)$ and $B_{r/2}(y)$, we obtain
\[
 \G(f(x),f(y))\le |f(x)|+|f(y)|\le C\sqrt{H(r)}\le Cr^{\alpha_0}\le Ct^\alpha.
\]
Otherwise, $r>16t$ and $H(r/2)>(1-\delta)H(r)$. Because
$H(r/2)\le H(r)$ by subharmonicity, this automatically implies
$H(r)>0$, so Lemma~\ref{lem:height-split}\textup{(ii)} yields a split
$\tilde f$ on $B_{r/8}(x)$. By \eqref{precise}, the Lipschitz
splitting preserves Lebesgue representatives, and on $B_{r/16}(x)$
the Lebesgue representative of $\tilde f$ agrees everywhere with its
continuous representative given by the induction hypothesis. Since
$y\in B_{r/16}(x)$ and
$\av_{B_{r/8}(x)}|\tilde f|^2=\av_{B_{r/8}(x)}|f|^2\le H(r)$ by
subharmonicity, Lemma~\ref{lem:split-center}\textup{(i)} and the
rescaled induction hypothesis on $B_{r/8}(x)$ give
\[
 \G(f(x),f(y))\le\G(\tilde f(x),\tilde f(y))
 \le C\sqrt{H(r)}(t/r)^{\alpha'}
 \le Cr^{\alpha_0}(t/r)^{\alpha'}
 \le Ct^\alpha,
\]
using $r\le 1/4<1$ and $t/r<1/16<1$ in the last step. Finally, for
$t>1/128$, the estimate follows from the boundedness of $|f|$ on
$B_{1/2}$.
\end{proof}

\subsection{The singular set}\label{subsec:singular}

We work with the continuous representative of $f$ given by
Theorem~\ref{main}. A point $x$ is regular for a factor $f^b$ if, in
a neighborhood of $x$, $f^b$ can be written as a sum of harmonic
sheets such that any two sheets either coincide identically or are
everywhere distinct. We write $\Sigma(f)$ for the set of points that
fail to be regular for at least one factor. In particular, when $f$
consists of a single factor, $\Sigma(f)$ coincides with the usual
singular set of a stationary $Q$-valued map.

\begin{corollary}\label{cor:singular}
Under the hypotheses of Theorem~\ref{main}, we have
$\dim_{\HH}\Sigma(f)\le m-1$. 
\end{corollary}

\begin{proof}
We induct on the complexity $Q-\#\{\text{factors}\}$; when the
complexity is zero, every factor is a single-valued harmonic map and
$\Sigma(f)=\emptyset$. By Lemma~\ref{lem:split-center}\textup{(ii)},
we may center each factor without changing $\Sigma(f)$ (since
subtracting a smooth harmonic function preserves both harmonicity of
sheets and pairwise coincidences). Form the single $Q$-valued map
$F:=\sum_b f^b$ by taking the union of all sheets with
multiplicities; its barycenter vanishes identically. Summing
\eqref{eq:outer} over $b$ and using \eqref{eq:inner} shows that $F$
is Dir-stationary, so its associated measure $E_F$ satisfies
\cite[Def.~3.1]{HSgraphs}. Hence \cite[Thm.~3.2]{HSgraphs} gives
\[
 F\equiv Q[\![0]\!]
 \qquad\text{or}\qquad
 \dim_{\HH}\{x:F(x)=Q[\![0]\!]\}\le m-1.
\]
In the first case, every average-free factor vanishes identically, so
$\Sigma(f)=\emptyset$.

In the second case, let $Z:=\{x:F(x)=Q[\![0]\!]\}$, and fix any
$x\notin Z$. Then some average-free factor $f^b$ is nonzero at $x$; since
its barycenter is zero, not all of its sheets can coincide at $x$, so
$f^b(x)$ has a strictly positive projected gap along some unit vector
$\ell$. By the continuity given by Theorem~\ref{main}, this gap
persists uniformly on a sufficiently small ball $B$ around $x$, so
Lemma~\ref{lem:split-center}\textup{(i)} yields a split $\tilde f$
on $B$ of strictly smaller complexity. Because the two split groups
$f^+$ and $f^-$ remain pointwise disjoint on $B$, we have
$\Sigma(f)\cap B=\Sigma(\tilde f)\cap B$, and the induction
hypothesis gives $\dim_{\HH}(\Sigma(f)\cap B)\le m-1$. Covering the
open complement of $Z$ by countably many such balls and combining the
resulting bound with $\dim_{\HH}Z\le m-1$ yields
$\dim_{\HH}\Sigma(f)\le m-1$.

\end{proof}

\section*{AI Disclosure}
The author used ChatGPT~6.2~Astra during the development of this paper to assist in exploring proof strategies, checking intermediate estimates, and refining the exposition. All mathematical statements, proofs, and references were independently verified by the author, who takes full responsibility for the contents of the paper.

\bibliographystyle{abbrv}
\bibliography{stationary_refs}

\end{document}